\documentclass[11pt]{article}  
\usepackage{amsmath}
\usepackage{amssymb}
\usepackage{theorem}
\usepackage{euscript}
\usepackage{authblk}
\usepackage{verbatim}

\usepackage{ifthen}
\usepackage{xifthen}
\usepackage{xcolor}
\usepackage{fullpage}
\usepackage[english]{babel}
\usepackage{mathtools}
\usepackage{color}

\usepackage{hyperref}
\hypersetup
{
	colorlinks,
	citecolor=black,
	filecolor=black,
	linkcolor=black,
	urlcolor=magenta
}
\hypersetup{linktocpage} %-------------------------------------------------------------------------

\newtheorem{theorem}{Theorem}[section]
\newtheorem{lemma}[theorem]{Lemma}
\newtheorem{corollary}[theorem]{Corollary}
\numberwithin{equation}{section}
\newtheorem{proposition}[theorem]{Proposition}

\newtheorem{remark}{Remark}[section]
\numberwithin{equation}{section}
\def\ZZd{{\mathbb Z}^d}

\def\ZZ{{\mathbb Z}}

\def\RRd{{\mathbb R}^d}

\def\CC{{\mathbb C}}
\def\CC{{\mathbb C}}

\def\NN{{\mathbb N}}
\def\RR{{\mathbb R}}

\def\Vv{{\mathbb P}}

\def\Vv{{\mathcal P}}

\def\Bb{{\mathcal B}}
\def\TT{{\mathbb T}}

\def\RRd{{\mathbb R}^d}
\def\TTd{{\mathbb T}^d}

\def\ZZd{{\mathbb Z}^d}

\def\Bb{{\mathcal B}}

\def\Dd{{\mathcal D}}

\def\Pp{{\mathcal P}}

\def\Vv{{\mathcal V}}
\def\CC{{\mathbb C}}
\def\ZZ{{\mathbb Z}}
\def\NN{{\mathbb N}}
\def\RR{{\mathbb R}}

\def\TT{{\mathbb T}}

\def\RRd{{\mathbb R}^d}
\def\TTd{{\mathbb T}^d}

\def\supp{\operatorname{supp}}

\def\endproof{\vbox{\hrule height0.6pt\hbox{\vrule height1.3ex% 
width0.6pt\hskip0.8ex\vrule width0.6pt}\hrule height0.6pt}}
\newcommand{\ba}{{\boldsymbol{a}}}
\newcommand{\bb}{{\boldsymbol{b}}}

\newcommand{\be}{{\boldsymbol{e}}}

\newcommand{\bk}{{\boldsymbol{k}}}
\newcommand{\bell}{{\boldsymbol{\ell}}}

\newcommand{\bh}{{\boldsymbol{h}}}

\newcommand{\bm}{{\boldsymbol{m}}}

\newcommand{\bs}{{\boldsymbol{s}}}
\newcommand{\bt}{{\boldsymbol{t}}}
\newcommand{\bx}{{\boldsymbol{x}}}

\newcommand{\by}{{\boldsymbol{y}}}

\newcommand{\bz}{{\boldsymbol{z}}}

\newcommand{\bW}{{\boldsymbol{W}}}

\newcommand{\bone}{{\boldsymbol{1}}}

\newcommand{\bbeta}{{\boldsymbol{\beta}}}

\newcommand{\bzero}{{\boldsymbol{0}}}
\newcommand{\rd}{{\rm d}} 
 
\newcommand{\bu}{{\boldsymbol{u}}}
\newcommand{\bv}{{\boldsymbol{v}}}
\newcommand{\bw}{{\boldsymbol{w}}}
\newcommand{\bc}{{\boldsymbol{c}}}
\newcommand{\bg}{{\boldsymbol{g}}}
\newcommand{\Tq}{{\mathcal T}(Q_n)}
\newcommand{\SQ}{S_{Q_n}}

\title{\sffamily {Least squares sampling recovery of mixed smoothness classes beyond the $L_2$ case}}

\author[a]{Dinh D\~ung}
\affil[a]{Information Technology Institute, Vietnam National University, Hanoi
	\protect\\
	144 Xuan Thuy, Cau Giay, Hanoi, Vietnam
	\protect\\
 dinhzung@gmail.com}

\date{\ttfamily  \today}
\begin{document}
\maketitle

\begin{abstract}
	We study the linear sampling widths $\varrho_m(\mathbf{W}^r_p, L_p)$ of the classes $\mathbf{W}^r_p$ of periodic functions on the $d$-dimensional torus, $d \ge 2$, with bounded mixed derivative, for $2 < p < \infty$ and $r > 1/2$. The best known upper bound $m^{-r}(\log m)^{(d-1)(r+1/2)}$ is given by Smolyak's algorithms, and it was conjectured to be sharp; the known lower bound is $m^{-r}(\log m)^{(d-1)r}$. We prove that a weighted least squares approximation by trigonometric polynomials with frequencies from a step hyperbolic cross, at points selected from random points by the deterministic sparsification of Cohen, Nelson and Woodruff, gives the upper bound $m^{-r}(\log m)^{(d-1)r+\varepsilon}(\log\log m)^{\varepsilon'}$, where $\varepsilon = \varepsilon(p,d,r)$ and $\varepsilon' = \varepsilon'(p,d,r)$ are explicit and tend to $0$ as $p \to 2$. Hence, as $p \to 2$, this bound approaches the sharp bound of Dolbeault, Krieg and Ullrich for $p = 2$. It is better than the bound of Smolyak's algorithms for every $r > 1/2$ and every $p$ in an interval $(2, p_*(r))$ which does not depend on $d$, and it disproves the conjecture in this range. We also prove that the plain least squares approximation at $m$ independent uniformly distributed random points gives the weaker upper bound $m^{-r}(\log m)^{dr+\varepsilon}(\log\log m)^{\varepsilon'}$, which still improves the bound of Smolyak's algorithms for $p$ close to $2$ if $d > 2r+1$. The main new ingredient is the transfer of the stability of least squares from $L_2$ to $L_p$ by interpolation with $L_q$, $q \sim \log\log m$. Both algorithms are constructive, with high probability of success.
	

\end{abstract}

\section{Introduction}
\label{Introduction}

Let $\TTd$ be the $d$-dimensional torus, which we identify with $[0,1)^d$ equipped with the Lebesgue measure, and let $\bW^r_p$ be the unit ball of the periodic Sobolev space of functions with bounded mixed derivative of order $r$ in $L_p(\TTd)$. For a class $\bW$ of continuous functions and $1 \le p \le \infty$, the linear sampling widths are defined as
\begin{equation} \label{varrho_m}
\varrho_m(\bW, L_p)
:= \
\inf_{\bx^1, \ldots, \bx^m \in \TTd} \ \inf_{\psi_1, \ldots, \psi_m \in L_p(\TTd)} \ \sup_{f \in \bW} \Bigg\|f - \sum_{i=1}^m f(\bx^i)\psi_i\Bigg\|_p .
\end{equation}
The problem of finding the exact order of $\varrho_m(\bW^r_p, L_p)$ is one of the outstanding open problems in multivariate approximation, see \cite[Open Problem 1.4]{DTU18B}. For $1 < p < \infty$ and $r > \max\{1/p, 1/2\}$, it is known that
\begin{equation} \label{known}
m^{-r}(\log m)^{(d-1)r}
\ \lesssim \
\varrho_m(\bW^r_p, L_p)
\ \lesssim \
m^{-r}(\log m)^{(d-1)(r + 1/2)}.
\end{equation}
The upper bound is given by Smolyak's sparse grid algorithms \cite{Tem1993}, and the lower bound by the linear widths, see \cite[Theorem 4.5.1 and Chapter 5]{DTU18B}. In \cite[Conjecture 5.6.2]{DTU18B} it was conjectured that the upper bound in \eqref{known} gives the exact order.

In the case $p = 2$, Krieg and Ullrich \cite{KU2021a} proved, by using least squares approximation at random points, the upper bound $m^{-r}(\log m)^{rd}$, which is better than the upper bound in \eqref{known} for $d > 2r + 1$, and in this way disproved \cite[Conjecture 5.6.2]{DTU18B} for $p = 2$ (see also \cite{KU2021b}). Dolbeault, Krieg and Ullrich \cite{DKU2023} proved, in a non-constructive way, that $\varrho_m(\bW^r_2, L_2) \asymp m^{-r}(\log m)^{(d-1)r}$ for $r > 1/2$. Recently,  Chkifa, Dolbeault, Krieg and Ullrich \cite[Corollary 12, Theorem 21 and Example 29]{CDKU2026} have given a constructive proof of the upper bound in this result: a randomized algorithm, whose expected running time is polynomial in $m$ (with a degree depending on $r$) and whose output is always correct, selects $2m$ points and weights such that the weighted least squares approximation attains the order $m^{-r}(\log m)^{(d-1)r}$ in $L_2$. Their results on the order of the error concern $L_2$; for $2 < p \le \infty$ and a general $m$-dimensional space, they obtain for plain least squares the factor $m^{1/2 - 1/p}$ in front of the best approximation in $L_\infty$ \cite[Corollary 16]{CDKU2026}, which cannot be avoided in general. For $p \not= 2$, the problem remains open. For the approximation of $\bW^r_p$ in $L_p$, $p > 2$, the least squares approach of \cite{KPUU2025} gives the rate
$
m^{-(r - 1/2 + 1/p)}(\log m)^{(d-1)(r - 1/2 + 1/p)}
$
\cite[Corollary 21]{KPUU2025} (numbering of arXiv:2305.07539v5), which is weaker than \eqref{known} already in the power of $m$. The sharp results on Smolyak's algorithms concern the approximation of $\bW^r_p$ in $L_q$ for $2 \le p < q < \infty$ and $1 < p < q \le 2$ (see \cite[Theorem 5.4.1]{DTU18B}); we are not aware of a result for the approximation of $\bW^r_p$ in $L_p$, $p > 2$, which improves \eqref{known}.

Our first main result is an upper bound in which, as $p \to 2$, the exponent of $\log m$ tends to the sharp exponent $(d-1)r$ and the exponent of $\log\log m$ tends to $0$. For $2 < p < \infty$, we put
\begin{equation} \label{sparse-exponents}
\varepsilon_p := 1 - \tfrac2p,
\quad
\gamma_* := \tfrac32(d-1)(p-2),
\quad
\tau_* := (7d-5)(p-2).
\end{equation}
For $\bs \in \NN_0^d$, let
$$
\rho(\bs) := \big\{\bk \in \ZZd: \lfloor 2^{s_j-1}\rfloor \le |k_j| < 2^{s_j}, \ j = 1, \ldots, d\big\}
$$
be the dyadic blocks.
	For $n \in \NN$, we denote by 
	$$Q_n := \bigcup_{|\bs|_1 \le n}\rho(\bs)$$
	 the step hyperbolic cross, $|Q_n| \asymp 2^nn^{d-1}$ (here $|Q|$ denotes the cardinality of a finite set $Q$),
	and by $\Tq$ the space of trigonometric polynomials with frequencies from $Q_n$.

\begin{theorem} \label{thm:sparse}
Let $d \ge 2$, $r > 1/2$ and $2 < p < \infty$. There are constants $C, C'$ depending only on $d$, $p$ and $r$ such that for every sufficiently large $n$ there is an integer $M_0 \le C|Q_n|n^{1+\gamma_*}(\log n)^{\tau_*}$ with the following property. If $X_0$ is a sequence of $M_0$ independent uniformly distributed random points in $\TTd$, then, with probability at least $1 - 5|Q_n|^{-1}$, a deterministic polynomial-time algorithm selects from $X_0$ at most
$$
C|Q_n|\,n^{\gamma_*}(\log n)^{\tau_*}
$$
points $\bx^i$, $i \in J$, and weights $\lambda_i > 0$, such that the weighted least squares operator $A_\lambda$ onto $\Tq$ with these points and weights satisfies
\begin{equation} \label{main-sparse}
\sup_{f \in \bW^r_p}\|f - A_\lambda f\|_p \ \le \ C'(\log n)^{(d-1)\varepsilon_p}\,n^{\frac32(d-1)\varepsilon_p}\,2^{-rn}.
\end{equation}
\end{theorem}

\begin{corollary} \label{cor:sparse}
Let $d \ge 2$, $r > 1/2$ and $2 < p < \infty$. Then
\begin{equation} \label{rate-sparse}
\varrho_m(\bW^r_p, L_p)
\ \lesssim \
m^{-r}(\log m)^{(d-1)r + \varepsilon(p,d,r)}(\log\log m)^{\varepsilon'(p,d,r)},
\end{equation}
where the quantities 
	\begin{equation} \label{varepsilon(p,d,r):=}
 \varepsilon(p,d,r)\ := \ \gamma_*r + \tfrac32(d-1)\varepsilon_p
\ \ \text{and} \ \
\varepsilon'(p,d,r)\ := \ (d-1)\varepsilon_p + \tau_*r
\end{equation}
tend to $0$  as $p \to 2$.
\end{corollary}

\begin{remark} \label{rem:sharp}
{\rm
	The bound \eqref{rate-sparse} is better than the upper bound in \eqref{known} if and only if $\varepsilon(p,d,r) < (d-1)/2$, i.e.,
	\begin{equation} \label{condition-sparse}
		3r(p-2) + 3\Big(1 - \tfrac2p\Big) \ < \ 1,
	\end{equation}
	which holds if and only if
	$$
	2 \ < \ p \ < \ p_*(r) \ := \ \frac{6r - 2 + \sqrt{(6r - 2)^2 + 72r}}{6r}
	$$
(see the proof of Corollary \ref{cor:sparse}). Hence, Corollary~\ref{cor:sparse} shows that \cite[Conjecture 5.6.2]{DTU18B} is false for every $d \ge 2$, $r > 1/2$ and $2 < p < p_*(r)$. For example, $p_*(1) = (4 + \sqrt{88})/6 \approx 2.2301$ and $p_*(2) \approx 2.1350$. As $p \to 2$, the exponents of $\log m$ and $\log\log m$ in \eqref{rate-sparse} tend to those of the sharp bound $\varrho_m(\bW^r_2, L_2) \asymp m^{-r}(\log m)^{(d-1)r}$ of \cite{DKU2023}, while for Smolyak's algorithms the gap to the lower bound in \eqref{known} is $(d-1)/2$ for all $p$.
}
\end{remark}

Our second result concerns the plain least squares approximation at random points, without a selection and without weights. Its exponent of $\log m$ is larger by $r$, because of the factor $\log|Q_n|$ in the number of points required by the matrix Chernoff inequality.

\begin{theorem} \label{thm:main}
Let $d \ge 2$, $r > 1/2$, $2 < p < \infty$. There are constants $C, C'$ depending only on $d$, $p$ and $r$ such that for every sufficiently large $n$ there is an integer
$$
M_n \ \le \ C|Q_n|\, n^{1+\gamma_*}(\log n)^{\tau_*}
$$
such that a sequence $X_n = (\bx^1, \ldots, \bx^{M_n})$ of $M_n$ independent uniformly distributed random points in $\TTd$ satisfies, with probability at least $1 - 4|Q_n|^{-1}$,
\begin{equation} \label{main}
\sup_{f \in \bW^r_p}\|f - A_{X_n}f\|_p \ \le \ C'(\log n)^{(d-1)\varepsilon_p}\,n^{\frac32(d-1)\varepsilon_p}2^{-rn},
\end{equation}
where $A_X$ is the least squares operator onto $\Tq$. 

Hence, for $m$ sufficiently large, if $n=n(m)$ is the largest integer with 
$C|Q_n|n^{1+\gamma_*}(\log n)^{\tau_*} \le m$, then $M_{n(m)} \le m$  and, with probability at least 
$1 - 4|Q_{n(m)}|^{-1}$,
	\begin{equation} \label{main-rate}
	\varrho_m(\bW^r_p, L_p)
		\ \le \
\sup_{f \in \bW^r_p}\|f - A_{X_{n(m)}}f\|_p		
	\ \lesssim \
	m^{-r}(\log m)^{dr + \varepsilon(p,d,r)}(\log\log m)^{\varepsilon'(p,d,r)},
\end{equation}
where  $\varepsilon(p,d,r)$ and  $\varepsilon'(p,d,r)$ are as in \eqref{varepsilon(p,d,r):=}.
\end{theorem}

\begin{remark} \label{rem:compare}
{\rm
		The bound \eqref{main-rate} is better than the upper bound in \eqref{known} if and only if
		\begin{equation} \label{improvement-condition}
			\big(1 + \tfrac32(d - 1)(p - 2)\big)r + \tfrac32(d-1)\Big(1 - \frac2p\Big) \ < \ \frac{d-1}{2} .
		\end{equation}
		If $d > 2r + 1$, then \eqref{improvement-condition} holds for all $2 < p < p_0(d, r)$ with some $p_0(d,r) > 2$ (see Section \ref{Proofs}). This condition is stronger than \eqref{condition-sparse} and tends to it as $d \to \infty$. For example, for $r = 1$, \eqref{improvement-condition} gives no improvement for $d \le 3$, and $p_0 \approx 2.0750$, $2.1777$, $2.2052$ and $2.2253$ for $d = 4$, $10$, $20$ and $100$, respectively, compared with $p_*(1) \approx 2.2301$.
		}
\end{remark}

\noindent
{\it Methods.} Both algorithms in Theorems \ref{thm:sparse} and \ref{thm:main} are (weighted) least squares approximations from $\Tq$, and both proofs follow the same scheme. Since least squares reproduces $\Tq$, its error is at most the error $2^{-rn}$ of a fixed smooth hyperbolic cross approximation, plus the norm of the least squares operator (from the data with a discrete $L_p$-norm to $L_p$) times the discrete $L_p$-norm of the remainder at the sample points (Section \ref{RandomLS}). The discrete norm of the remainder is bounded by interpolation between $L_2$, where it is of order $2^{-rn}$, and $L_\infty$, where it loses the factor $n^{d-1}$. The least squares operator is the inverse of the empirical Gram operator composed with a synthesis operator, which we bound by a Littlewood--Paley argument (Section \ref{LP}). The empirical Gram operator is close to the identity in $L_2$, and only polynomially bounded in $n$ in $L_q$, $q \asymp \log n$; by interpolation, it is close to the identity also in $L_p$ for $p$ close to $2$, at the price of an oversampling by a power of $n$ which vanishes as $p \to 2$ (Section \ref{Stability}). All losses are powers of $n \asymp \log m$, which gives $\varepsilon(p,d,r)$ and $\varepsilon'(p,d,r)$. For Theorem \ref{thm:sparse}, we select weighted points from random points by the stable rank sparsification of Cohen, Nelson and Woodruff \cite{CNW2016}, applied simultaneously to the trigonometric system, the tails and the Haar functions of dyadic rectangles; this removes the factor $\log|Q_n|$ of the matrix Chernoff inequality and preserves the localization properties of random points (Section \ref{Sparsified}).

The main new ingredients are the transfer of the stability of the empirical Gram operator from $L_2$ to $L_p$ by interpolation with $L_q$, $q \asymp \log n$, and the use of the Haar functions in the sparsification; the other ingredients are modifications of known arguments.

\begin{remark} \label{rem:open}
{\rm
We do not know whether there is $p_0 > 2$ such that
$$
\varrho_m(\bW^r_p, L_p) \ \le \ C(p,\varepsilon)\, m^{-r}(\log m)^{(d-1)r + \varepsilon}
$$
for all $2 < p < p_0$ and every $\varepsilon > 0$, where $C(p,\varepsilon)$ depends also on $d$ and $r$. On the source of the exponent $\varepsilon(p,d,r)$, see Remark \ref{rem:exponent}.
}
\end{remark}

The paper is organized as follows. In Section \ref{Preliminaries} we give the notation and known results. In Section \ref{RandomLS} we prove the reduction to the operator norm and to the discrete norms of the tails, collect the properties of random points, and bound the discrete norms of the tails. In Section \ref{LP} we bound the synthesis operator and $\SQ$ in $L_q$. In Section \ref{Stability} we prove the stability of  the empirical Gram operator in $L_p$ and Theorem \ref{thm:main}. In Section \ref{Sparsified} we prove Theorem \ref{thm:sparse} and Corollary \ref{cor:sparse}. In Appendix \ref{Appendix} we prove the quantitative Littlewood--Paley inequalities used in Section \ref{LP}, and in Appendix \ref{AppendixB} we prove Lemma \ref{lemma:sparse-points} on the selection of the weighted points.

\section{Preliminaries}
\label{Preliminaries}

In this section we fix the notation and collect the facts which we use: the smooth dyadic decomposition, the smooth truncation $P_nf \in \Tq$ and its error \eqref{f-P_n}, the kernel $K_n$ of the tails $f - P_nf$, and the bound of $\|K_n\|_1$ (Lemma \ref{lemma:Bernoulli}), which is the only source of the factor $n^{d-1}$ in the bound of the tails at the sample points (Theorem \ref{thm:tails}).

For $\bk, \bx \in \RRd$, we write $(\bk, \bx) := \sum_{j=1}^d k_jx_j$ and $e_\bk(\bx) := e^{2\pi i(\bk,\bx)}$. For $f \in L_1(\TTd)$ and $\varphi \in L_\infty(\TTd)$, we put
$$
\langle f, \varphi \rangle := \int_{\TTd} f(\bx)\overline{\varphi(\bx)} \, \rd \bx, \qquad \hat f(\bk) := \langle f, e_\bk \rangle, \quad \bk \in \ZZd.
$$
Distances on $\TT = [0,1)$ are taken modulo $1$, and for a function on $\TTd$ we use its values on $[-1/2, 1/2)^d$ when estimating its decay.  Throughout the paper, $d \ge 2$, and $C$ denotes a constant depending only on $d$, $p$ and $r$ (and on the fixed $\alpha$ and $\eta_0$, and on the auxiliary parameters $C_0$ and $L$ where indicated), which may be different at different places, $A \lesssim B$ means $A \le CB$, and $A \asymp B$ means $A \lesssim B$ and $B \lesssim A$. For a measurable set $E \subset \TTd$, we denote by $|E|$ its Lebesgue measure; for a finite set $Q$, $|Q|$ is its cardinality, as in Section \ref{Introduction}. We use the Riesz--Thorin interpolation theorem for linear operators between $L_p$-spaces with respect to different measures, see, e.g., \cite[Theorem 1.1.1]{BL1976}.

\noindent
{\it Hyperbolic crosses.} For $\bk \in \ZZd$, let $\bs(\bk)$ be the unique $\bs \in \NN_0^d$ with $\bk \in \rho(\bs)$, and put $N := |Q_n|$. We denote by
 $$
 D_{Q_n} := \sum_{\bk \in Q_n}e_\bk
 $$ 
 the hyperbolic cross Dirichlet kernel associated with $Q_n$, and by 
 $$
 \SQ f := f * D_{Q_n}
 $$
  the corresponding hyperbolic cross Fourier partial sum. By the Marcinkiewicz multiplier theorem, for $1 < p < \infty$,
\begin{equation} \label{S_Q}
\|\SQ\|_{L_p \to L_p} \ \le \ C(p), \quad n \in \NN,
\end{equation}
see \cite[Corollary 11.4.4]{DTU18B}.

\noindent
{\it Smooth dyadic decomposition.} Let $\eta_0 \in C^\infty(\RR)$ be even, nonincreasing on $[0, \infty)$, $\eta_0 = 1$ on $[-1,1]$ and $\supp\eta_0 \subset [-2,2]$. Put $\eta_j(\xi) := \eta_0(2^{-j}\xi) - \eta_0(2^{-j+1}\xi)$, $j \in \NN$. Then $\eta_j \ge 0$, $\eta_0(\xi) = 0$ unless $|\xi| < 2$, and for $j \ge 1$, $\eta_j(\xi) = 0$ unless $2^{j-1} < |\xi| < 2^{j+1}$, and
$$
\sum_{j=0}^J\eta_j(\xi) = \eta_0(2^{-J}\xi), \qquad \sum_{j \in \NN_0}\eta_j \equiv 1 .
$$
For $j, J \in \NN_0$ and $\bs \in \NN_0^d$, we define
$$
\varphi_j := \sum_{k \in \ZZ}\eta_j(k)e_k,
\qquad
\Phi_J := \sum_{j=0}^J\varphi_j = \sum_{k \in \ZZ}\eta_0(2^{-J}k)e_k,
\qquad
\varphi_\bs(\bx) := \prod_{j=1}^d\varphi_{s_j}(x_j).
$$
We fix once and for all  the function $\eta_0$.
By the Poisson summation formula, $\varphi_j$ and $\Phi_J$ are periodizations of dilations of Schwartz functions, and hence for every $L \in \NN$,
\begin{equation} \label{decay}
|\varphi_j(x)| \ \le \ C_L2^j(1 + 2^j|x|)^{-L},
\qquad
|\Phi_J(x)| \ \le \ C_L2^J(1 + 2^J|x|)^{-L},
\quad x \in [-1/2, 1/2),
\end{equation}
where $C_L$ depends only on $L$ and $\eta_0$; in particular, $\|\varphi_j\|_1 \le C$ and $\|\Phi_J\|_1 \le C$. Differentiating the Poisson summation formula, we obtain also 
$|\varphi_j'(x)| \le C_L4^j(1 + 2^j|x|)^{-L}$. If $\eta_{s_j}(k_j) \not= 0$ for an integer $k_j \in \rho(s'_j)$, then $s_j \le s'_j \le s_j + 1$: for $s_j = 0$ this follows from $|k_j| < 2$, and for $s_j \ge 1$ from $2^{s_j - 1} < |k_j| < 2^{s_j + 1}$. Hence, for $\bk \in \rho(\bs')$ we have
$$
\eta_\bs(\bk) := \prod_{j=1}^d\eta_{s_j}(k_j) \ \not= \ 0 \quad \text{only if} \quad \bs \le \bs' \le \bs + \bone
$$
(componentwise). Hence, the operator and function
$$
P_nf := \sum_{|\bs|_1 \le n - d}\varphi_\bs * f,
\qquad
\Psi_n := \sum_{|\bs|_1 \le n}\varphi_\bs, \quad n > d,
$$
satisfy $P_nf \in \Tq$, $0 \le \hat\Psi_n \le 1$, $\hat\Psi_n = 1$ on $Q_n$ and $\hat\Psi_n(\bk) = 0$ for $\bk \notin Q_{n+d}$. In particular, $t = \Psi_n * t$ for $t \in \Tq$.

\noindent
{\it Classes with mixed smoothness.} Let $r > 0$ and $0 \le \alpha < 2$. The multivariate Bernoulli kernel $F_r$ is defined by 
$$\hat F_r(\bk) := \prod_{j=1}^d\omega_r(k_j),$$
 where $\omega_r(0) := 1$ and $\omega_r(k) := |k|^{-r}e^{-i\alpha\pi{\rm sign}(k)/2}$ for $k \not= 0$. In particular,
\begin{equation} \label{F_r}
|\hat F_r(\bk)| \ = \ \prod_{j=1}^d\max\{1, |k_j|\}^{-r} \ \le \ 2^{rd}2^{-r|\bs(\bk)|_1}, \quad \bk \in \ZZd.
\end{equation}
For $1 < p < \infty$, let 
$$
\bW^r_p := \{f = F_r * \varphi: \|\varphi\|_p \le 1\},
$$
 see \cite[Section 3.1]{DTU18B}. We fix once and for all the parameter $\alpha$ in the definition of $\bW^r_p$. If $r > 1/2$, then $F_r \in L_2(\TTd)$, and hence every $f \in \bW^r_p$, $p \ge 2$, is continuous. We will use the following bound of the error of the smooth truncation $P_n$ (for the Fourier partial sums $\SQ$ instead of $P_n$, see the proof of \cite[Theorem 4.13]{Tem2018} for $q = p$, which applies also to $P_n$): for $2 \le p < \infty$ and $r > 0$,
\begin{equation} \label{f-P_n}
\sup_{f \in \bW^r_p}\|f - P_nf\|_p \ \le \ C2^{-rn}, \quad n > d.
\end{equation}
It follows from the Littlewood--Paley characterization of $W^r_p$ by the smooth dyadic decomposition, 
$$
\Bigg\|\bigg(\sum_{\bs \in \NN_0^d}2^{2r|\bs|_1}|\varphi_\bs * f|^2\bigg)^{1/2}\Bigg\|_p \le C\|\varphi\|_p
$$
 for $f = F_r * \varphi$ (see \cite[Chapter 2]{ST1987}, \cite[Chapter 3]{Vyb2006} and \cite[Chapter 3]{DTU18B}), and from the synthesis inequality 
 $$
 \bigg\|\sum_{\bs \in \NN_0^d}g_\bs\bigg\|_p \le C\Bigg\|\bigg(\sum_{\bs \in \NN_0^d}|g_\bs|^2\bigg)^{1/2}\Bigg\|_p, 
 \quad 1 <  p < \infty,
 $$
 for functions $g_\bs$ with $\hat g_\bs$ supported in $\supp\eta_\bs$. The latter follows by duality from the Littlewood--Paley inequality for the smooth dyadic blocks, which is a consequence of the Marcinkiewicz multiplier theorem (see the references above). With $g_\bs := \varphi_\bs * f$,
$$
\|f - P_nf\|_p \ \le \ C\Bigg\|\Bigg(\sum_{|\bs|_1 > n - d}|\varphi_\bs * f|^2\Bigg)^{1/2}\Bigg\|_p \ \le \ C2^{-r(n-d)}\|\varphi\|_p .
$$
If $f = F_r * \varphi$, then $f - P_nf = K_n * \varphi$, where
$$
K_n := F_r - P_nF_r = \sum_{|\bs|_1 > n - d}\varphi_\bs * F_r .
$$

The following lemma is the analog, for the smooth blocks $\varphi_\bs$, of the known bounds for the de la Vall\'ee Poussin blocks $A_\bs$, see \cite[(1.60), (4.68), Theorem 4.12 and the proof of Theorem 4.11]{Tem2018} and \cite[Section 3.3]{DTU18B}. We use $\varphi_\bs$ instead of $A_\bs$, since we need the faster decay \eqref{decay} of the kernels (see \eqref{decayV_l} and the proof of Lemma \ref{lemma:LP1}).

\begin{lemma} \label{lemma:Bernoulli}
Let $r > 0$. Then $\|\varphi_\bs * F_r\|_1 \le C2^{-r|\bs|_1}$ for every $\bs \in \NN_0^d$, and $\|K_n\|_1 \le Cn^{d-1}2^{-rn}$ for $n > d$.
\end{lemma}

\begin{proof}
Let $A_\bs$ be the de la Vall\'ee Poussin blocks, see \cite[Subsections 1.3.1 and 3.2.5]{Tem2018}: $\hat A_s(k) \not= 0$ only if $k = 0$ for $s = 0$, and only if $2^{s-2} < |k| < 2^s$ for $s \ge 1$ \cite[(4.18)]{Tem2018}, and $\sum_{s \in \NN_0}\hat A_s \equiv 1$. Since $F_r$ is a tensor product of univariate Bernoulli kernels, \cite[(1.59)--(1.60)]{Tem2018} gives $\|A_\bs * F_r\|_1 \le C2^{-r|\bs|_1}$, and $F_r = \sum_{\bs' \in \NN_0^d}A_{\bs'} * F_r$ with convergence in $L_1(\TTd)$. If $\eta_{s_j}(k) \not= 0$ and $\hat A_{s'_j}(k) \not= 0$ for some $k \in \ZZ$, then $s_j \le s'_j \le s_j + 2$. Hence, since $\|\varphi_\bs\|_1 \le C$,
$$
\|\varphi_\bs * F_r\|_1 \ \le \ \sum_{\bs \le \bs' \le \bs + 2\cdot\bone}\|\varphi_\bs\|_1\|A_{\bs'} * F_r\|_1 \ \le \ C2^{-r|\bs|_1}.
$$
The bound of $\|K_n\|_1$ follows by summation over $|\bs|_1 > n - d$, since the number of $\bs \in \NN_0^d$ with $|\bs|_1 = j$ is at most $(j+1)^{d-1}$ (cf.\ the proof of \cite[Theorem 4.11]{Tem2018}).
\hfill
\end{proof}

\section{Least squares at random points}
\label{RandomLS}

In this section, we reduce the error of least squares to the norm of the least squares operator and to the discrete norms of the tails at the sample points (Section \ref{Reduction}), collect three properties of random points which hold with high probability (Section \ref{Random}), and bound the discrete norms of the tails (Section \ref{Tails}). The norm of the least squares operator is bounded in Sections \ref{LP} and \ref{Stability}.

\subsection{Least squares approximation and a reduction}
\label{Reduction}

Let $X = (\bx^1, \ldots, \bx^M)$ be an ordered collection of points of $\TTd$, and let 
$$
G := \big(e_\bk(\bx^i)\big)_{1 \le i \le M, \, \bk \in Q_n}
$$ 
be the sampling matrix. We assume that $X$ is a uniqueness set for $\Tq$, i.e., $G$ has full rank $N$. The least squares operator $A_X$ is defined by
$$
A_Xg := \operatorname*{argmin}_{t \in \Tq}\sum_{i=1}^M|g(\bx^i) - t(\bx^i)|^2 .
$$
The coefficient vector of $A_Xg$ is $(G^*G)^{-1}G^*(g(\bx^i))_{i=1}^M$, so that 
$$
A_Xg = \sum_{i=1}^Mg(\bx^i)\psi_i
$$
 with some $\psi_i \in \Tq$, and $A_Xt = t$ for $t \in \Tq$. We use the same notation $A_X$ for the linear mapping $\ba \mapsto \sum_{i=1}^M a_i\psi_i$ on $\CC^M$. We denote by $\mu_M$ the normalized counting measure on $\{1, \ldots, M\}$, so that, for $1 \le p < \infty$, 
$$
\|\ba\|_{L_p(\mu_M)} := \bigg(M^{-1}\sum_{i=1}^M|a_i|^p\bigg)^{1/p}, \quad \ba \in \CC^M,
$$
and put
$$
C_A(X) := \|A_X\|_{L_p(\mu_M) \to L_p(\TTd)},
$$
and
	\begin{equation} \label{H:=}
		H := M^{-1}G^*G.		
	\end{equation}
	
The following lemma is the standard argument for linear algorithms which reproduce $\Tq$; for $p = 2$, with the tails measured through the sample values, see \cite{KU2021a}.

\begin{lemma} \label{lemma:reduction}
Let $2 \le p < \infty$, $r > 1/2$, $n > d$, and let $X$ be a uniqueness set for $\Tq$. Then
$$
\sup_{f \in \bW^r_p}\|f - A_Xf\|_p \ \le \ C2^{-rn} + C_A(X)\sup_{f \in \bW^r_p}\Bigg(\frac{1}{M}\sum_{i=1}^M|f(\bx^i) - P_nf(\bx^i)|^p\Bigg)^{1/p}.
$$
\end{lemma}

\begin{proof}
Let $f \in \bW^r_p$ and $g := f - P_nf$. Since $P_nf \in \Tq$ and $A_X$ reproduces $\Tq$, we have $f - A_Xf = g - A_Xg$. Hence, by \eqref{f-P_n} and the definition of $C_A(X)$, 
$$
\|f - A_Xf\|_p \le \|g\|_p + \|A_Xg\|_p \le C2^{-rn} + C_A(X)\|(g(\bx^i))_i\|_{L_p(\mu_M)}.
$$
\hfill
\end{proof}

\noindent
{\it A factorization of $A_X$.} For $\ba \in \CC^M$, we put
$$
B_X\ba := \frac{1}{M}\sum_{i=1}^Ma_iD_{Q_n}(\cdot - \bx^i),
\qquad
\Vv_X\ba := \frac{1}{M}\sum_{i=1}^Ma_i\Psi_n(\cdot - \bx^i).
$$
Since 
$$
\langle t, B_X\ba\rangle = M^{-1} \sum_{i=1}^M t(\bx^i)\overline{a_i}
$$
 for $t \in \Tq$, the operator $B_X$ is the adjoint of the sampling operator $t \mapsto (t(\bx^i))_{i=1}^M$ from $(\Tq, L_2)$ to $L_2(\mu_M)$. The coefficient vector of $B_X\ba$ is $M^{-1}G^*\ba$, and since $\hat\Psi_n = 1$ on $Q_n$, $B_X\ba = \SQ(\Vv_X\ba)$. We define the operator $T_X$ on $\Tq$ by
$$
T_Xt := B_X\big((t(\bx^i))_{i=1}^M\big), \quad \text{i.e.,} \quad \widehat{T_Xt}(\bk) = \frac{1}{M}\sum_{i=1}^Mt(\bx^i)\overline{e_\bk(\bx^i)}, \quad \bk \in Q_n .
$$
If $t = \sum_{\bk' \in Q_n}c_{\bk'}e_{\bk'}$, then 
$$\widehat{T_Xt}(\bk) = \sum_{\bk' \in Q_n}H_{\bk,\bk'}c_{\bk'},$$
 i.e., the matrix of $T_X$ with respect to the orthonormal basis $\{e_\bk\}_{\bk \in Q_n}$ of $\Tq \subset L_2(\TTd)$ is $H$. Since the coefficient vector of $A_X\ba$ is $(G^*G)^{-1}G^*\ba = H^{-1}(M^{-1}G^*\ba)$, we obtain the factorization of $A_X$:
\begin{equation} \label{factorization}
A_X\ba = T_X^{-1}B_X\ba = T_X^{-1}\SQ(\Vv_X\ba), \quad \ba \in \CC^M .
\end{equation}
The operators $A_X$, $T_X$, $B_X$ and $\Vv_X$ depend also on $n$, which is fixed; we do not indicate this dependence.
Consequently, with 
$$K_p(X) := \|T_X^{-1}\|_{(\Tq, L_p) \to (\Tq, L_p)},$$
 by \eqref{S_Q},
\begin{equation} \label{C_A-bound}
C_A(X) \ \le \ C(p)K_p(X)\|\Vv_X\|_{L_p(\mu_M) \to L_p(\TTd)} .
\end{equation}

\subsection{Properties of random points}
\label{Random}

In this subsection, $X = (\bx^1, \ldots, \bx^M)$ is a sequence of $M$ independent uniformly distributed random points in $\TTd$, and $N := |Q_n| \le M \le 2^{C_0n}$ with a fixed constant $C_0$. We will use the following three events. The event $\mathcal E_1$ gives the stability of least squares in $L_2$, $\mathcal E_2$ is used in the localization arguments, and $\mathcal E_3$ controls the tails at the sample points.

\noindent
{\it The event $\mathcal{E}_1(\delta)$: $\|H - I\| \le \delta$}, where 
$H$ is as in \eqref{H:=}, 
$0 < \delta \le 1/2$ and $\|\cdot\|$ is the spectral norm.

\noindent
{\it The event $\mathcal{E}_2$: upper bounds on the numbers of points in dyadic rectangles.} Let $\mathcal{R}$ be the family of the rectangles
$$
R = \prod_{j=1}^d\big[2^{-a_j}l_j, 2^{-a_j}(l_j + 2)\big) \quad (\text{modulo } 1)
$$
with $a_j \in \{0, 1, \ldots, n\}$ and $l_j \in \{0, \ldots, 2^{a_j} - 1\}$. The event $\mathcal{E}_2$ is that every $R \in \mathcal{R}$ contains at most $C_1(M|R| + \log M)$ points of $X$, where $C_1 := e^2 + 2d + 2$.

\noindent
{\it The event $\mathcal{E}_3$: an upper bound in $\ell_2$ including the tails.} For $\bk \in \ZZd$, we put $w_\bk := 1$ if $|\bs(\bk)|_1 \le n$, and $w_\bk := 2^{-r(|\bs(\bk)|_1 - n)}$ if $|\bs(\bk)|_1 > n$. The event $\mathcal{E}_3$ is that
\begin{equation} \label{H-upper}
\sum_{i=1}^M\Bigg|\sum_{\bk \in \ZZd}w_\bk a_\bk e_\bk(\bx^i)\Bigg|^2 \ \le \ 2M\sum_{\bk \in \ZZd}|a_\bk|^2
\end{equation}
for every finitely supported sequence $(a_\bk)_{\bk \in \ZZd}$.

Part (i) of the following lemma is the standard application of the matrix Chernoff inequality in the analysis of least squares methods, see, e.g., \cite{CM2017, KU2021a}. Part (iii) is a variant of the bounds for the tails by infinite-dimensional concentration inequalities in \cite{KU2021a} (based on a result of Mendelson and Pajor) and \cite{MU2021}; we use the matrix Chernoff inequality with intrinsic dimension \cite{Tro2015} and a truncation argument.

\begin{lemma} \label{lemma:events}
Let $r > 1/2$. There is a constant $C_2 \ge 6$ depending only on $d$ and $r$ such that the following holds.

\noindent
(i) If $M \ge C_2\delta^{-2}N\log N$, then $\mathbb{P}(\mathcal{E}_1(\delta)) \ge 1 - 2N^{-1}$.

\noindent
(ii) $\mathbb{P}(\mathcal{E}_2) \ge 1 - M^{-1}$.

\noindent
(iii) If $M \ge C_2N\log N$, then $\mathbb{P}(\mathcal{E}_3) \ge 1 - N^{-1}$.
\end{lemma}

\begin{proof}
(i) Let $\be(\bx) := (\overline{e_\bk(\bx)})_{\bk \in Q_n}$ (with conjugated entries, so that $\be(\bx)^*\bc = \sum_{\bk \in Q_n}c_\bk e_\bk(\bx)$). Then $H = \sum_{i=1}^MX_i$ with the independent positive semidefinite matrices $X_i := M^{-1}\be(\bx^i)\be(\bx^i)^*$, $\lambda_{\max}(X_i) = M^{-1}\|\be(\bx^i)\|_2^2 = N/M$, and $\mathbb{E}H = I$. By the matrix Chernoff inequality \cite[Theorem 5.1.1]{Tro2015} and the elementary inequalities $e^{\delta}(1+\delta)^{-(1+\delta)} \le e^{-\delta^2/3}$ and $e^{-\delta}(1-\delta)^{-(1-\delta)} \le e^{-\delta^2/2}$ for $0 \le \delta \le 1$, we have 
$$
\mathbb{P}(\|H - I\| > \delta) \le 2N\exp(-\delta^2M/(3N)) \le 2N^{1 - C_2/3} \le 2N^{-1}.
$$

(ii) For a fixed $R \in \mathcal{R}$, the number $Z$ of points of $X$ in $R$ is a binomial random variable with mean $\mu := M|R|$. For $t > \mu$, Markov's inequality applied to $e^{\lambda Z}$ with $\lambda := \log(t/\mu)$ and $\mathbb{E}e^{\lambda Z} \le e^{\mu(e^\lambda - 1)}$ gives $\mathbb{P}(Z \ge t) \le (e\mu/t)^t$, and hence $\mathbb{P}(Z \ge t) \le e^{-t}$ for $t \ge e^2\mu$. With $t := C_1(M|R| + \log M)$ we obtain the probability at most $M^{-C_1}$. Since $|\mathcal{R}| \le (2^{n+1} - 1)^d \le (2M)^d \le M^{2d}$ (notice that $M \ge N \ge 2^n$ and $M \ge 2$), the union bound gives $\mathbb{P}(\mathcal{E}_2^c) \le M^{2d - C_1} \le M^{-1}$.

(iii) Let $W := \sum_{\bk \in \ZZd}w_\bk^2$. Since $|\rho(\bs)| = 2^{|\bs|_1}$ and $r > 1/2$, we have
$$
W \ \le \ N + \sum_{j \ge 1}(n + j + 1)^{d-1}2^{n+j}2^{-2rj} \ \le \ C_rN,
$$
where $C_r$ depends only on $d$ and $r$. For $J \in \NN$, let 
$$
\by_i^{(J)} := (w_\bk\overline{e_\bk(\bx^i)})_{\bk \in Q_{n+J}} \ \ \ \text{and}  \ \ 
Y^{(J)} := \sum_{i=1}^M\by_i^{(J)}\by_i^{(J)*}.
$$
The matrices $\by_i^{(J)}\by_i^{(J)*}$ are independent and positive semidefinite, $$
\lambda_{\max}(\by_i^{(J)}\by_i^{(J)*}) = \|\by_i^{(J)}\|_2^2 =: W_J \le W,
$$
 and
$$
\mathbb{E}Y^{(J)} = M\,{\rm diag}(w_\bk^2)_{\bk \in Q_{n+J}},
$$
which has the spectral norm $\mu_{\max} = M$ and the intrinsic dimension ${\rm tr}(\mathbb{E}Y^{(J)})/\|\mathbb{E}Y^{(J)}\| = W_J$. By the matrix Chernoff inequality with intrinsic dimension \cite[Theorem 7.2.1]{Tro2015} with $\varepsilon = 1$, whose condition $\varepsilon \ge W_J/M$ holds since $M \ge C_2N\log N \ge W \ge W_J$ for $C_2 \ge C_r$,
$$
\mathbb{P}\big(\lambda_{\max}(Y^{(J)}) \ge 2M\big) \ \le \ 2W_J\Big(\frac{e}{4}\Big)^{M/W_J} \ \le \ 2W\Big(\frac{e}{4}\Big)^{M/W},
$$
since the function $x \mapsto x(e/4)^{M/x}$ is increasing. The right-hand side is at most $N^{-1}$ if $M \ge C_2N\log N$ with $C_2$ large enough (depending on $C_r$). Since $Y^{(J)}$ is a principal submatrix of $Y^{(J+1)}$, the events $F_J := \{\lambda_{\max}(Y^{(J)}) \le 2M\}$ decrease in $J$, and by the continuity of probability, $\mathbb{P}(\bigcap_JF_J) \ge 1 - N^{-1}$. Every finitely supported sequence $(a_\bk)$ is supported in some $Q_{n+J}$, and then the left-hand side of \eqref{H-upper} equals $\ba^*Y^{(J)}\ba$, where $\ba := (a_\bk)_{\bk \in Q_{n+J}}$. Hence, $\bigcap_JF_J = \mathcal{E}_3$ (which shows also that $\mathcal{E}_3$ is measurable), and $\mathbb{P}(\mathcal{E}_3) \ge 1 - N^{-1}$.
\hfill
\end{proof}

The following consequence of $\mathcal E_2$ is the only property of random points which is used in the localization arguments of Sections \ref{LP} and \ref{Stability}; in Section \ref{Sparsified}, it is replaced by Lemma \ref{lemma:sparse-points}(iv).

\begin{lemma} \label{lemma:counting}
Assume that $\mathcal{E}_2$ holds and $N \le M \le 2^{C_0n}$. Let $\bu \in \NN_0^d$ with $\max_ju_j \le n$ and $|\bu|_1 \le n$. Then for every $L \ge d + 1$,
$$
\sup_{\bz \in \TTd}\frac{1}{M}\sum_{i=1}^M\prod_{j=1}^d\big(1 + 2^{u_j}|z_j - x_j^i|\big)^{-L} \ \le \ C_L2^{-|\bu|_1},
$$
where $|z_j - x^i_j|$ denotes the distance on the circle $\TT$.
\end{lemma}

\begin{proof}
For $\bm \in \NN_0^d$ and $\bz \in \TTd$, let 
$$
B_\bm(\bz) := \{\by: |y_j - z_j| \le 2^{m_j - u_j}, \ j = 1, \ldots, d\}.
$$
 If $m_j \le u_j$, the interval $\{|y_j - z_j| \le 2^{m_j - u_j}\}$ is covered by two intervals $[2^{-a_j}l_j, 2^{-a_j}(l_j + 2))$ with $a_j = u_j - m_j \in \{0, \ldots, n\}$; if $m_j > u_j$, it is covered by $\TT$, i.e., by one interval with $a_j = 0$. Hence, $B_\bm(\bz)$ is covered by at most $2^d$ rectangles from $\mathcal{R}$ of area at most $2^d2^{|\bm|_1 - |\bu|_1}$, and on $\mathcal{E}_2$,
$$
\#\big(X \cap B_\bm(\bz)\big) \ \le \ C\big(M2^{|\bm|_1 - |\bu|_1} + \log M\big),
$$
{where $\#(X \cap B)$ denotes the number of indices $i$ with $\bx^i \in B$ (i.e., the points are counted with multiplicity).}
Moreover, $2^{|\bu|_1}\log M/M \le C2^nn/(2^nn^{d-1}) \le C$, since $M \ge N \ge c2^nn^{d-1}$, $\log M \le C_0n$ and $d \ge 2$.

The point $\bx^i$ with $\bx^i \in B_\bm(\bz) \setminus \bigcup_{\bm' < \bm}B_{\bm'}(\bz)$ (with $\bm' < \bm$ meaning $\bm' \le \bm$, $\bm' \not= \bm$) satisfies 
$$
\prod_j(1 + 2^{u_j}|z_j - x_j^i|)^{-L} \le 2^{-L(|\bm|_1 - d)}.
$$
 Hence, the left-hand side is at most
$$
\frac{C}{M}\sum_{\bm \in \NN_0^d}2^{-L|\bm|_1}\big(M2^{|\bm|_1 - |\bu|_1} + \log M\big) \ \le \ C2^{-|\bu|_1}\Big(1 + \frac{2^{|\bu|_1}\log M}{M}\Big) \ \le \ C2^{-|\bu|_1} .
$$
\hfill
\end{proof}

\subsection{Discrete norms of the tails}
\label{Tails}

The following bound of the discrete norms of the tails uses only the property \eqref{H-upper} of the points; the strategy of its proof is explained at the beginning of the proof.

\begin{theorem} \label{thm:tails}
Let $2 \le p < \infty$, $r > 1/2$, $n > d$, and let $X = (\bx^1, \ldots, \bx^M)$ be an ordered collection of points satisfying \eqref{H-upper} with the constant $2$ replaced by $\beta$. Then
$$
\sup_{f \in \bW^r_p}\Bigg(\frac{1}{M}\sum_{i=1}^M|f(\bx^i) - P_nf(\bx^i)|^p\Bigg)^{1/p} \ \le \ C\beta^{1/p}n^{(d-1)(1 - 2/p)}2^{-rn} .
$$
\end{theorem}

\begin{proof}
For $f = F_r * \varphi \in \bW^r_p$, we have $f - P_nf = K_n * \varphi$. Hence, the left-hand side equals the norm from $L_p(\TTd)$ to $L_p(\mu_M)$ of the sampling operator
$$
T\varphi := \big((K_n * \varphi)(\bx^i)\big)_{i=1}^M .
$$
Since $r > 1/2$, we have $K_n \in L_2(\TTd)$, so that $K_n * \varphi$ is continuous for $\varphi \in L_2(\TTd) \supset L_\infty(\TTd)$, and $T$ is defined on $L_2(\TTd)$. We bound $\|T\|$ at the endpoints $p = 2$ and $p = \infty$ and apply the Riesz--Thorin theorem. At $p = 2$ we use the assumption \eqref{H-upper} on the points, which gives a bound without a power of $n$; this is the argument of Krieg and Ullrich (see the proof of \cite[Theorem 1]{KU2021a}), where the tails at the sample points are bounded by the spectral norm of the weighted matrix of the tails, and \eqref{H-upper} plays the role of this bound. At $p = \infty$ we use only the bound of $\|K_n\|_1$ in Lemma \ref{lemma:Bernoulli}, which holds for arbitrary points but loses the factor $n^{d-1}$. The interpolation gives the factor $n^{(d-1)(1 - 2/p)}$, which tends to $1$ as $p \to 2$.

{\it The endpoint $p = \infty$.} By Lemma \ref{lemma:Bernoulli}, for every $\bx \in \TTd$,
$$
|(K_n * \varphi)(\bx)| \le \|K_n\|_1\|\varphi\|_\infty \le Cn^{d-1}2^{-rn}\|\varphi\|_\infty.
$$
 Hence,
$$
\|T\|_{L_\infty \to L_\infty(\mu_M)} \ \le \ Cn^{d-1}2^{-rn} .
$$

{\it The endpoint $p = 2$.} We have
$$
K_n * \varphi = \sum_{\bk \in \ZZd}m_n(\bk)\hat\varphi(\bk)e_\bk
$$
with
$$
m_n(\bk) := \hat F_r(\bk)\Bigg(1 - \sum_{|\bs|_1 \le n - d}\eta_\bs(\bk)\Bigg).
$$
For $\bk \in \rho(\bs')$, we have $\eta_\bs(\bk) \not= 0$ only if $\bs \le \bs'$ (Section \ref{Preliminaries}). Hence, if $|\bs(\bk)|_1 \le n - d$, then 
$$\sum_{|\bs|_1 \le n - d}\eta_\bs(\bk) = \sum_{\bs \in \NN_0^d}\eta_\bs(\bk) = 1
$$ 
and $m_n(\bk) = 0$. Moreover, $0 \le \sum_{|\bs|_1 \le n - d}\eta_\bs \le 1$, and by \eqref{F_r}, $|m_n(\bk)| \le 2^{rd}2^{-r|\bs(\bk)|_1}$. Therefore, $|m_n(\bk)| \le 2^{2rd}2^{-rn}w_\bk$ for all $\bk \in \ZZd$: for $n - d < |\bs(\bk)|_1 \le n$ we have $w_\bk = 1$ and $2^{-r|\bs(\bk)|_1} \le 2^{rd}2^{-rn}$, and for $|\bs(\bk)|_1 > n$ we have $2^{-r|\bs(\bk)|_1} = 2^{-rn}w_\bk$. For a trigonometric polynomial $\varphi$, the assumption \eqref{H-upper} with $a_\bk := m_n(\bk)\hat\varphi(\bk)/w_\bk$ gives
$$
\frac{1}{M}\sum_{i=1}^M|(K_n * \varphi)(\bx^i)|^2
\ \le \
\beta\sum_{\bk \in \ZZd}|a_\bk|^2
\ \le \
2^{4rd}\beta 2^{-2rn}\|\varphi\|_2^2 .
$$
Since the trigonometric polynomials are dense in $L_2(\TTd)$ and, for every $\bx$, $\varphi \mapsto (K_n * \varphi)(\bx)$ is continuous on $L_2(\TTd)$, this inequality holds for all $\varphi \in L_2(\TTd)$. Hence,
$$
\|T\|_{L_2 \to L_2(\mu_M)} \ \le \ 2^{2rd}\beta^{1/2}2^{-rn} .
$$

{\it Interpolation.} By the Riesz--Thorin theorem with $1/p = \theta/2 + (1 - \theta)/\infty$, i.e., $\theta = 2/p$,
$$
\|T\|_{L_p \to L_p(\mu_M)}
\ \le \
\big(2^{2rd}\beta^{1/2}2^{-rn}\big)^{2/p}\big(Cn^{d-1}2^{-rn}\big)^{1 - 2/p}
\ \le \
C\beta^{1/p}n^{(d-1)(1-2/p)}2^{-rn}.
$$
\hfill
\end{proof}

\section{A one-parameter Littlewood--Paley argument}
\label{LP}

In this section we bound the norm of $\Vv_X$ from $L_p(\mu_M)$ to $L_p(\TTd)$, which is one of the two factors in the bound \eqref{C_A-bound} of the least squares operator. Since the bound is needed also in $L_q$ with $q \asymp \log n$ (Section \ref{Stability}), we keep track of the dependence on $q$. The idea is to group the blocks $\varphi_\bs$, $|\bs|_1 \le n$, of $\Psi_n$ into the $\asymp n^{d-1}$ blocks
$$
\Psi_{n,\bell}(\bz) := \Bigg(\prod_{j=1}^{d-1}\varphi_{\ell_j}(z_j)\Bigg)\Phi_{n - |\bell|_1}(z_d),
\quad \bell = (\ell_1, \ldots, \ell_{d-1}) \in \NN_0^{d-1}, \ |\bell|_1 \le n .
$$
Summing $\varphi_\bs$ over $s_d \in \{0, \ldots, n - |\bell|_1\}$ with $(s_1, \ldots, s_{d-1}) = \bell$, we obtain $\Psi_n = \sum_{|\bell|_1 \le n}\Psi_{n,\bell}$. By \eqref{decay}, with $\bu := (\bell, n - |\bell|_1) \in \NN_0^d$, $|\bu|_1 = n$,
\begin{equation} \label{decayV_l}
|\Psi_{n,\bell}(\bw)| \ \le \ C_L2^n\prod_{j=1}^d(1 + 2^{u_j}|w_j|)^{-L},
\qquad
\|\Psi_{n,\bell}\|_1 \ \le \ C .
\end{equation}
The same grouping of the de la Vall\'ee Poussin blocks is used in the proof of $\|V_{Q_n}\|_1 \asymp n^{d-1}$ in \cite[Lemma 4.2]{Tem2018}. Thus every block $\Psi_{n,\bell}$ is localized at the scales of rectangles of the same area $2^{-n}$, which contain on average $M2^{-n} \ge c\,n^{d-1}$ random points. The cancellation between the blocks is used only in the first $d - 1$ variables, by the Littlewood--Paley inequality of Lemma \ref{lemma:LP1} below.

\noindent
{\it Partial sums and sharp dyadic blocks.} For $L \in \NN_0$ and a function $h$ on $\TT$, let 
$$
S_Lh := D_L * h = \sum_{|k| \le L}\hat h(k)e_k
$$
 be the Fourier partial sum, and let $\Delta_0 := S_0$ and $\Delta_s := S_{2^s - 1} - S_{2^{s-1} - 1}$, $s \in \NN$, be the sharp dyadic blocks, so that $\widehat{\Delta_sh} = \chi_{\rho(s)}\hat h$. For $\bell \in \NN_0^{d-1}$, we denote by $\Delta_\bell$ the operator on functions on $\TTd$ which applies $\Delta_{\ell_j}$ in the variable $z_j$, $j = 1, \ldots, d-1$, and by $S^{(d)}_L$ the partial sum $S_L$ in the variable $z_d$.

\begin{lemma} \label{lemma:LP1}
Let $2 \le q < \infty$, and let $F_\bell \in L_q(\TTd)$, $\bell \in \Lambda$, where $\Lambda \subset \NN_0^{d-1}$ is finite, be such that $\hat F_\bell(\bk) = 0$ unless{, for every $j = 1, \ldots, d-1$, either $\eta_{\ell_j}(k_j) \not= 0$ or $k_j \in \rho(\ell_j)$}. Then
$$
\Bigg\|\sum_{\bell \in \Lambda}F_\bell\Bigg\|_q
\ \le \
(Cq)^{d-1}\Bigg\|\Bigg(\sum_{\bell \in \Lambda}|F_\bell|^2\Bigg)^{1/2}\Bigg\|_q,
$$
where $C$ depends only on $\eta_0$.
\end{lemma}

\begin{proof}
For $j \in \NN_0$, let
$$
\psi_j := \sum_{j' \in \NN_0, \ |j' - j| \le 1}\varphi_{j'} .
$$
Then $\hat\psi_j = 1$ on the support of $\eta_j$ and on $\rho(j)$: we have $\hat\psi_0(\xi) = \eta_0(\xi/2)$, $\hat\psi_1(\xi) = \eta_0(\xi/4)$ and, for $j \ge 2$,
$$
\hat\psi_j(\xi) \ = \ \eta_{j-1}(\xi) + \eta_j(\xi) + \eta_{j+1}(\xi) \ = \ \eta_0(2^{-j-1}\xi) - \eta_0(2^{-j+2}\xi),
$$
which equals $1$ for $2^{j-1} \le |\xi| \le 2^{j+1}$; hence
\begin{equation} \label{psi-rho}
\hat\psi_s = 1 \ \text{on} \ \rho(s), \quad \text{i.e.,} \quad \Delta_sh = \Delta_s(\psi_s * h), \quad s \in \NN_0
\end{equation}
(with $\Delta_s$ as defined before Lemma \ref{lemma:LP1}). Moreover, $0 \le \hat\psi_j \le 1$, $\psi_j$ is real and even, and $|\psi_j(w)| \le C2^j(1 + 2^j|w|)^{-3}$, $|\psi_j'(w)| \le C4^j(1 + 2^j|w|)^{-3}$ by \eqref{decay} and the corresponding bound for $\varphi_j'$. For a function $h$ on $\TTd$, we denote by $\psi_\bell *' h$ the convolution of $h$ with $\prod_{j=1}^{d-1}\psi_{\ell_j}(z_j)$ in the variables $z_1, \ldots, z_{d-1}$. By the assumption, $F_\bell = \psi_\bell *' F_\bell$. Hence, for $h \in L_{q'}(\TTd)$, $1/q + 1/q' = 1$, by the Cauchy--Schwarz inequality in $\ell_2$ and H\"older's inequality,
$$
\Bigg|\Bigg\langle\sum_{\bell \in \Lambda}F_\bell, h\Bigg\rangle\Bigg|
=
\Bigg|\sum_{\bell \in \Lambda}\langle F_\bell, \psi_\bell *' h\rangle\Bigg|
\le
\Bigg\|\Bigg(\sum_{\bell \in \Lambda}|F_\bell|^2\Bigg)^{1/2}\Bigg\|_q\Bigg\|\Bigg(\sum_{\bell \in \NN_0^{d-1}}|\psi_\bell *' h|^2\Bigg)^{1/2}\Bigg\|_{q'} .
$$
Hence, it is sufficient to prove that for $1 < s \le 2$,
\begin{equation} \label{LP1-dual}
\Bigg\|\Bigg(\sum_{\bell \in \NN_0^{d-1}}|\psi_\bell *' h|^2\Bigg)^{1/2}\Bigg\|_s
\ \le \
\Big(\frac{C}{s - 1}\Big)^{d-1}\|h\|_s,
\end{equation}
since $1/(q' - 1) = q - 1$. This inequality is proved in Appendix \ref{Appendix} (Proposition \ref{prop:LP-app}).
\hfill
\end{proof}

\begin{theorem} \label{thm:VX}
Assume that $\mathcal{E}_2$ and $\mathcal{E}_3$ hold and $N \le M \le 2^{C_0n}$. Then for every $2 \le q < \infty$,
\begin{equation} \label{VX-q}
\|\Vv_X\|_{L_q(\mu_M) \to L_q(\TTd)} \ \le \ (Cq)^{d-1}(n+1)^{(d-1)/2},
\end{equation}
and for every $2 < p < \infty$ and $n \ge 3$ with $2 + \log n \ge p$,
\begin{equation} \label{VX-p}
\|\Vv_X\|_{L_p(\mu_M) \to L_p(\TTd)} \ \le \ C(\log n)^{(d-1)(1-2/p)}n^{(d-1)(1/2 - 1/p)} .
\end{equation}
\end{theorem}

\begin{proof}
Let $\ba \in \CC^M$, and put 
$$\Vv_\bell\ba := M^{-1}\sum_{i=1}^M a_i\Psi_{n,\bell}(\cdot - \bx^i),$$
 so that $\Vv_X\ba = \sum_{|\bell|_1 \le n}\Vv_\bell\ba$. The Fourier coefficients of $\Vv_\bell\ba$ are
$$
\hat\Psi_{n,\bell}(\bk)\,\frac1M\sum_{i=1}^Ma_i\overline{e_\bk(\bx^i)},
$$
and they vanish unless $\eta_{\ell_j}(k_j) \not= 0$ for $j = 1, \ldots, d-1$. Hence, by Lemma \ref{lemma:LP1} and Minkowski's inequality in $L_{q/2}$,
$$
\|\Vv_X\ba\|_q
\ \le \
(Cq)^{d-1}\Bigg\|\Bigg(\sum_{|\bell|_1 \le n}|\Vv_\bell\ba|^2\Bigg)^{1/2}\Bigg\|_q
\ \le \
(Cq)^{d-1}\Bigg(\sum_{|\bell|_1 \le n}\|\Vv_\bell\ba\|_q^2\Bigg)^{1/2}.
$$
For a fixed $\bell$, the norm of $\Vv_\bell$ from $L_1(\mu_M)$ to $L_1(\TTd)$ is at most $\|\Psi_{n,\bell}\|_1 \le C$, and its norm from $L_\infty(\mu_M)$ to $L_\infty(\TTd)$ is
$$
\sup_{\by \in \TTd}\frac1M\sum_{i=1}^M|\Psi_{n,\bell}(\by - \bx^i)| \ \le \ C
$$
by \eqref{decayV_l} and Lemma \ref{lemma:counting} with $\bu = (\bell, n - |\bell|_1)$ and $L = d + 1$. By the Riesz--Thorin theorem, $\|\Vv_\bell\|_{L_q(\mu_M) \to L_q} \le C$. Since the number of $\bell \in \NN_0^{d-1}$ with $|\bell|_1 \le n$ is at most $(n+1)^{d-1}$, we obtain \eqref{VX-q}.

To prove \eqref{VX-p}, we estimate the norm of $\Vv_X$ from $L_2(\mu_M)$ to $L_2(\TTd)$. Since $0 \le \hat\Psi_n \le 1$ and $\hat\Psi_n = 0$ outside $Q_{n+d}$, by Parseval's identity,
$$
\|\Vv_X\ba\|_2^2 \ \le \ \sum_{\bk \in Q_{n+d}}\Bigg|\frac{1}{M}\sum_{i=1}^Ma_i\overline{e_\bk(\bx^i)}\Bigg|^2
= \frac{1}{M^2}\sup_{\|\bb\|_{\ell_2} \le 1}\Bigg|\sum_{i=1}^Ma_i\overline{\sum_{\bk \in Q_{n+d}}b_\bk e_\bk(\bx^i)}\Bigg|^2 .
$$
For $\bk \in Q_{n+d}$, we have $w_\bk \ge 2^{-rd}$. Hence, by \eqref{H-upper} with $a_\bk := b_\bk/w_\bk$, $$
\sum_{i=1}^M\Bigg|\sum_{\bk \in Q_{n+d}}b_\bk e_\bk(\bx^i)\Bigg|^2 \le 2^{2rd+1}M\|\bb\|_{\ell_2}^2,
$$
 and by the Cauchy--Schwarz inequality, 
 $$
 \|\Vv_X\ba\|_2^2 \le 2^{2rd+1}M^{-1}\sum_{i=1}^M|a_i|^2 = 2^{2rd+1}\|\ba\|_{L_2(\mu_M)}^2.
 $$
  Now let $q := 2 + \log n \ge p$, and let $\theta \in [0,1)$ be defined by $1/p = \theta/2 + (1 - \theta)/q$. Then
$$
1 - \theta = \frac{1/2 - 1/p}{1/2 - 1/q} = \Big(1 - \frac2p\Big)\Big(1 + \frac{2}{\log n}\Big) \ \le \ 1,
$$
and by the Riesz--Thorin theorem and \eqref{VX-q},
$$
\|\Vv_X\|_{L_p(\mu_M) \to L_p} \ \le \ 2^{(rd + 1/2)\theta}\big((Cq)^{d-1}(n+1)^{(d-1)/2}\big)^{1-\theta} \ \le \ C(\log n)^{(d-1)(1-2/p)}n^{(d-1)(1/2 - 1/p)},
$$
since 
$$
n^{(d-1)(1 - \theta)/2} = n^{(d-1)(1/2 - 1/p)}n^{(d-1)(1 - 2/p)/\log n} \le e^{d-1}n^{(d-1)(1/2 - 1/p)}
$$ and 
$$
(Cq)^{(d-1)(1-\theta)} \le C(\log n)^{(d-1)(1-2/p)}(C\log n)^{2(d-1)/\log n} \le C(\log n)^{(d-1)(1-2/p)}.
$$
\hfill
\end{proof}

By duality, since $\Psi_n$ is real and even, \eqref{VX-q} is equivalent to the inequality
$$
\Bigg(\frac1M\sum_{i=1}^M|(\Psi_n * h)(\bx^i)|^{q'}\Bigg)^{1/q'} \ \le \ (Cq)^{d-1}(n+1)^{(d-1)/2}\|h\|_{q'}, \quad h \in L_{q'}(\TTd), \quad \frac1q + \frac1{q'} = 1,
$$
i.e., to a one-sided discretization inequality in $L_{q'}$, $1 < q' \le 2$, for the functions $\Psi_n * h$, whose spectra are contained in $Q_{n+d}$, with the norm of $h$ instead of the norm of $\Psi_n * h$ on the right-hand side. Marcinkiewicz-type discretization inequalities for the hyperbolic cross polynomials were studied in \cite{Tem2017, Tem2021}, see also the survey \cite{KKLT2022} and the discussion before Lemma \ref{lemma:RDI-q}; we are not aware of a bound of the form \eqref{VX-q} or \eqref{VX-p}, with an explicit dependence on $n$ and $q$, in the literature.

\noindent
{\it The norm of $\SQ$ in $L_q$.} By \eqref{S_Q}, $\|\SQ\|_{L_q \to L_q} \le C(q)$ uniformly in $n$. In Section \ref{Stability}, we need this bound for $q \asymp \log n$, and hence an explicit dependence on $q$, which we did not find in the literature.

\begin{lemma} \label{lemma:SQ-q}
For $2 \le q < \infty$ and $n \in \NN$,
$$
\|\SQ\|_{L_q \to L_q} \ \le \ (Cq)^{3d-2},
$$
where $C$ depends only on $d$ and $\eta_0$.
\end{lemma}

\begin{proof}
For $\bell \in \NN_0^{d-1}$ with $|\bell|_1 \le n$, we have 
$$
\bigcup_{s_d = 0}^{n - |\bell|_1}\rho(s_d) = \{k_d: |k_d| \le L_\bell\}
$$
 with $L_\bell := 2^{n - |\bell|_1} - 1$. Hence, grouping the dyadic blocks $\rho(\bs)$, $|\bs|_1 \le n$, with the same first $d - 1$ components, we obtain for $h \in L_q(\TTd)$
$$
\SQ h \ = \ \sum_{|\bell|_1 \le n}F_\bell,
\qquad
F_\bell \ := \ S^{(d)}_{L_\bell}\Delta_\bell h .
$$
The Fourier coefficients of $F_\bell$ vanish unless $k_j \in \rho(\ell_j)$, $j = 1, \ldots, d-1$. By Lemma \ref{lemma:LP1}, by the first inequality of Lemma \ref{lemma:partial-sums} applied in the variable $z_d$ for fixed $z_1, \ldots, z_{d-1}$ (and Fubini's theorem), and by Lemma \ref{lemma:sharp-LP},
\begin{align*}
\|\SQ h\|_q
& \ \le \
(Cq)^{d-1}\Bigg\|\Bigg(\sum_{|\bell|_1 \le n}|S^{(d)}_{L_\bell}\Delta_\bell h|^2\Bigg)^{1/2}\Bigg\|_q
\ \le \
(Cq)^{d-1}q\,\Bigg\|\Bigg(\sum_{\bell \in \NN_0^{d-1}}|\Delta_\bell h|^2\Bigg)^{1/2}\Bigg\|_q
\\
& \ \le \
(Cq)^{d-1}q\,(Cq^2)^{d-1}\|h\|_q .
\end{align*}
\hfill
\end{proof}

\section{\texorpdfstring{Stability of $T_X$ in $L_p$ and proof of Theorem \ref{thm:main}}{Stability of T\_X in L\_p and proof of Theorem 1.3}}
\label{Stability}

By \eqref{C_A-bound} and Theorem \ref{thm:VX}, it remains to show that $K_p(X) \le 2$, i.e., that $T_X$ is stably invertible on $(\Tq, L_p)$. On the event $\mathcal E_1(\delta)$, $T_X$ is $\delta$-close to the identity in $L_2$. We show that, for $p$ close to $2$, it is also close to the identity in $L_p$, by interpolation between $L_2$ and $L_q$, $q = 2 + \log n$, where $T_X - I$ is only polynomially bounded in $n$. This is the main point of the proof, and it determines the oversampling.

\subsection{\texorpdfstring{Stability of $T_X$ in $L_p$}{Stability of T\_X in L\_p}}

Let $E_X := T_X - I$ on $\Tq$, where $I$ is the identity. Since the matrix of $T_X$ in the orthonormal basis $\{e_\bk\}_{\bk \in Q_n}$ is $H$ defined in \eqref{H:=}, we have
\begin{equation} \label{E_X-2}
\|E_X\|_{(\Tq, L_2) \to (\Tq, L_2)} = \|H - I\|.
\end{equation}
{We extend $E_X$ to all functions by putting, for $\varphi \in L_1(\TTd)$,
$$
\tilde E\varphi \ := \ T_X(\SQ\varphi) - \SQ\varphi
\ = \ \frac{1}{M}\sum_{i=1}^M(\SQ\varphi)(\bx^i)D_{Q_n}(\cdot - \bx^i) - \SQ\varphi ,
$$
i.e., $\tilde E = (T_X - I)\SQ$.
Then $\tilde E$ is a linear operator with values in $\Tq$, $\tilde Et = E_Xt$ for $t \in \Tq$, and by \eqref{E_X-2} and $\|\SQ\|_{L_2 \to L_2} = 1$,
\begin{equation} \label{tildeE-2}
\|\tilde E\|_{L_2 \to L_2} \ \le \ \|H - I\| .
\end{equation}
We will interpolate $\tilde E$ between $L_2$ and $L_q$ with $q = 2 + \log n$.}

Two-sided Marcinkiewicz-type discretization inequalities in $L_q$ for $\Tq$ at random points were obtained by Temlyakov \cite{Tem2017, Tem2021}, see also the survey \cite{KKLT2022}; there the number of points depends on $q$ and the constants are not explicit in $q$. The following one-sided inequality is cruder (it has the factor $(n+1)^{d-1}$), but it holds on the event $\mathcal E_2$ simultaneously for all $q$, with a constant independent of $q$, which is what we need for $q \asymp \log n$.

\begin{lemma} \label{lemma:RDI-q}
Assume that $\mathcal E_2$ holds and $N \le M \le 2^{C_0n}$. Then for every $1 \le q < \infty$ and $t \in \Tq$,
$$
\Bigg(\frac1M\sum_{i=1}^M|t(\bx^i)|^q\Bigg)^{1/q} \ \le \ C(n+1)^{d-1}\|t\|_q,
$$
where $C$ depends only on $d$, $C_0$ and $\eta_0$.
\end{lemma}

\begin{proof}
Since $\hat\Psi_n = 1$ on $Q_n$, we have
$$
t = \Psi_n * t = \sum_{|\bell|_1 \le n}\Psi_{n,\bell} * t .
$$
Fix $\bell$. By H\"older's inequality with respect to the measure $|\Psi_{n,\bell}(\bx - \by)|\,\rd\by$ and by \eqref{decayV_l},
$$
|(\Psi_{n,\bell} * t)(\bx)|^q \ \le \ \|\Psi_{n,\bell}\|_1^{q-1}\int_{\TTd}|\Psi_{n,\bell}(\bx - \by)||t(\by)|^q\,\rd\by \ \le \ C^{q-1}\int_{\TTd}|\Psi_{n,\bell}(\bx - \by)||t(\by)|^q\,\rd\by .
$$
By \eqref{decayV_l} and Lemma \ref{lemma:counting} with $\bu = (\bell, n - |\bell|_1)$ and $L = d + 1$,
$$
\sup_{\by \in \TTd}\frac1M\sum_{i=1}^M|\Psi_{n,\bell}(\bx^i - \by)| \ \le \ C .
$$
Hence,
$$
\frac1M\sum_{i=1}^M|(\Psi_{n,\bell} * t)(\bx^i)|^q \ \le \ C^{q-1}\int_{\TTd}|t(\by)|^q\,\frac1M\sum_{i=1}^M|\Psi_{n,\bell}(\bx^i - \by)|\,\rd\by \ \le \ C^q\|t\|_q^q .
$$
Summing over the at most $(n+1)^{d-1}$ vectors $\bell$ (Minkowski's inequality in $L_q(\mu_M)$), we obtain the claim.
\hfill
\end{proof}

\begin{lemma} \label{lemma:E-q}
Assume that $\mathcal E_2$ and $\mathcal E_3$ hold and $N \le M \le 2^{C_0n}$. Then for every $2 \le q < \infty$,
$$
\|\tilde E\|_{L_q \to L_q} \ \le \ C_4q^{7d-5}(n+1)^{\frac32(d-1)},
$$
where $C_4 \ge 1$ depends only on $d$, $r$, $C_0$ and $\eta_0$.
\end{lemma}

\begin{proof}
Let $\varphi \in L_q(\TTd)$, $t := \SQ\varphi \in \Tq$ and $\ba := (t(\bx^i))_{i=1}^M$. By the definition of $T_X$ and the identity $B_X\ba = \SQ(\Vv_X\ba)$ (which do not use the invertibility of $T_X$), $T_Xt = B_X\ba = \SQ(\Vv_X\ba)$, and hence $\tilde E\varphi = \SQ(\Vv_X\ba) - t$. Hence, by Lemma \ref{lemma:SQ-q}, \eqref{VX-q} and Lemma \ref{lemma:RDI-q},
$$
\|\tilde E\varphi\|_q
\ \le \
(Cq)^{3d-2}\Big((Cq)^{d-1}(n+1)^{\frac{d-1}{2}}\,C(n+1)^{d-1} + 1\Big)\|t\|_q
\ \le \
C_4q^{7d-5}(n+1)^{\frac32(d-1)}\|\varphi\|_q ,
$$
where we used once more $\|t\|_q \le (Cq)^{3d-2}\|\varphi\|_q$.
\hfill
\end{proof}

We now choose the precision $\delta$ in $\mathcal E_1(\delta)$ such that the interpolation gives $\|T_X - I\| \le 1/2$ in $L_p$; the size of $\delta^{-2}$ determines the oversampling factor in Theorem \ref{thm:main}.

\begin{lemma} \label{lemma:Kp}
{Let $2 < p < \infty$, and let $n \ge 3$ be such that $q := 2 + \log n \ge 2p$. Put
$$
\Lambda_n := C_4q^{7d-5}(n+1)^{\frac32(d-1)},
\qquad
\frac1p = \frac\theta2 + \frac{1 - \theta}{q},
\qquad
\delta := 2^{-1/\theta}\Lambda_n^{-(1-\theta)/\theta},
$$
with $C_4$ from Lemma \ref{lemma:E-q}. If $\mathcal{E}_1(\delta)$, $\mathcal{E}_2$ and $\mathcal{E}_3$ hold and $N \le M \le 2^{C_0n}$, then 
$$
\|E_X\|_{(\Tq, L_p) \to (\Tq, L_p)} \le 1/2 \quad \text{and} \quad  K_p(X) \le 2.
$$
 Moreover, $\delta \le 1/2$ and
\begin{equation} \label{delta}
\delta^{-2} \ \le \ C\Lambda_n^{p-2} \ \le \ C(\log n)^{(7d-5)(p-2)}n^{\frac32(d-1)(p-2)},
\end{equation}
where $C$ depends only on $d$, $p$, $r$, $C_0$ and $\eta_0$.}
\end{lemma}

\begin{proof}
{By \eqref{tildeE-2}, $\|\tilde E\|_{L_2 \to L_2} \le \delta$. By the Riesz--Thorin theorem between $L_2$ and $L_q$ (applied to $\tilde E$ on the whole spaces, so that no interpolation of subspaces is needed) and Lemma \ref{lemma:E-q},
$$
\|E_X\|_{(\Tq, L_p) \to (\Tq, L_p)} \ \le \ \|\tilde E\|_{L_p \to L_p} \ \le \ \delta^\theta\Lambda_n^{1-\theta} \ = \ \frac12,
$$
where the first inequality holds since $\tilde Et = E_Xt$ for $t \in \Tq$. Then $T_X = I + E_X$ is invertible on $(\Tq, L_p)$ with 
$$
T_X^{-1} = \sum_{k \ge 0}(-E_X)^k,
$$
 and $K_p(X) \le 2$. Since $\Lambda_n \ge 1$, we have $\delta \le 2^{-1/\theta} \le 1/2$. Further, $\theta = (1/p - 1/q)/(1/2 - 1/q)$, and hence, since $q \ge 2p$,
$$
\frac1\theta \ = \ \frac{p(q-2)}{2(q-p)} \ \le \ p,
\qquad
\frac{2(1 - \theta)}{\theta} \ = \ \frac{(p-2)q}{q - p} \ = \ (p - 2) + \frac{(p-2)p}{q - p} .
$$
Since $q - p \ge q/2 \ge (\log n)/2$ and $\log\Lambda_n \le C\log n$, we have $\Lambda_n^{(p-2)p/(q-p)} \le C$. Therefore,
$$
\delta^{-2} \ = \ 4^{1/\theta}\Lambda_n^{2(1-\theta)/\theta} \ \le \ 4^pC\Lambda_n^{p-2},
$$
which gives \eqref{delta}, since $q \le C\log n$.}
\hfill
\end{proof}

\begin{remark} \label{rem:exponent}
{\rm
The exponent $\varepsilon(p,d,r)$ in Theorems \ref{thm:sparse} and \ref{thm:main} comes from the factor $n^{\frac32(d-1)}$ in Lemma \ref{lemma:E-q}, which is the product of the factor $n^{d-1}$ of Lemma \ref{lemma:RDI-q} and the factor $n^{(d-1)/2}$ of Theorem \ref{thm:VX}. If the bound of Theorem \ref{thm:VX} for the selected points of Theorem \ref{thm:sparse} were independent of $n$, up to a power of $\log n$, the same proof would give Corollary \ref{cor:sparse} with $\varepsilon(p,d,r)$ replaced by $(d-1)\big((p-2)r + \varepsilon_p\big)$. The factor $n^{d-1}$ of Lemma \ref{lemma:RDI-q} cannot be replaced by a factor independent of $n$. Indeed, let $t := D_{Q_n}(\cdot - \bx^1)$. The left-hand side of Lemma \ref{lemma:RDI-q} is at least $\big(M^{-1}|t(\bx^1)|^q\big)^{1/q} = M^{-1/q}|Q_n|$, while $\|t\|_q \asymp 2^{(1-1/q)n}n^{(d-1)/q}$ for $1 < q < \infty$ \cite[Lemma 4.1]{Tem2018}, \cite[Lemma 2.3.1]{DTU18B}. Since $|Q_n| \asymp 2^nn^{d-1}$, the best constant in Lemma \ref{lemma:RDI-q} is at least
$$
c(q)\Big(\frac{|Q_n|}{M}\Big)^{1/q}n^{(d-1)(1 - 2/q)},
$$
which grows as a power of $n$ if $M \le C|Q_n|n^a$ and $q > 2 + a/(d-1)$.
}
\end{remark}

\subsection{Proof of Theorem \ref{thm:main}}
\label{Proofs}

The proof combines Lemma \ref{lemma:reduction}, Theorem \ref{thm:tails}, Theorem \ref{thm:VX} and Lemma \ref{lemma:Kp}.

{\it Proof of \eqref{main}.} Let $n$ be sufficiently large, $N = |Q_n|$, let {$\delta \le 1/2$ be as in Lemma \ref{lemma:Kp}, with $C_4$ from Lemma \ref{lemma:E-q} for $C_0 := 2$}, and let
$$
M := \big\lceil C_2\delta^{-2}N\log N\big\rceil .
$$
{This is the integer $M$ in Theorem \ref{thm:main}.} Then{, by \eqref{delta},}
$$
N \ \le \ M \ \le \ {C|Q_n|n^{1+\gamma_*}(\log n)^{\tau_*}},
$$
and $M \le 2^{2n}$ for $n$ large, since {$|Q_n|n^{1+\gamma_*}(\log n)^{\tau_*} = 2^{n + O(\log n)}$}. Let $X$ be a {sequence} of $M$ independent uniformly distributed random points. By Lemma \ref{lemma:events}, the events $\mathcal{E}_1(\delta)$, $\mathcal{E}_2$ and $\mathcal{E}_3$ hold simultaneously with probability at least $1 - 2N^{-1} - M^{-1} - N^{-1} \ge {1 - 4N^{-1}}${, since $M \ge N$}. Assume that they hold. Then $\lambda_{\min}(H) \ge 1 - \delta > 0$, so that $X$ is a uniqueness set for $\Tq$. By Lemma \ref{lemma:Kp}, $K_p(X) \le 2$, and by \eqref{C_A-bound} and Theorem \ref{thm:VX},
$$
C_A(X) \ \le \ C(\log n)^{(d-1)(1-2/p)}n^{(d-1)(1/2 - 1/p)} .
$$
By Theorem \ref{thm:tails} with $\beta = 2$,
$$
\sup_{f \in \bW^r_p}\Bigg(\frac{1}{M}\sum_{i=1}^M|f(\bx^i) - P_nf(\bx^i)|^p\Bigg)^{1/p} \ \le \ Cn^{(d-1)(1 - 2/p)}2^{-rn} .
$$
By Lemma \ref{lemma:reduction}, we obtain
$$
\sup_{f \in \bW^r_p}\|f - A_Xf\|_p \ \le \ C2^{-rn} + C(\log n)^{(d-1)(1-2/p)}n^{(d-1)(1/2 - 1/p) + (d-1)(1 - 2/p)}2^{-rn},
$$
which proves \eqref{main}, since
$$
(d-1)\Big(\frac12 - \frac1p\Big) + (d-1)\Big(1 - \frac2p\Big) = \frac32(d-1)\Big(1 - \frac2p\Big).
$$

\medskip
\noindent
{\it Proof of \eqref{main-rate}.} By \eqref{main}, for every sufficiently large $n$ there is a linear sampling algorithm $A_X$ using $M_n \le C|Q_n|n^{1+\gamma_*}(\log n)^{\tau_*}$ points with the error bound \eqref{main}. For $m$ sufficiently large, let $n$ be the largest integer with $C|Q_n|n^{1+\gamma_*}(\log n)^{\tau_*} \le m$. Since $|Q_n| \asymp 2^nn^{d-1}$, we have $m \asymp 2^nn^{d+\gamma_*}(\log n)^{\tau_*}$, $n \asymp \log m$, $\log n \asymp \log\log m$, and
$$
2^{-rn} \ \asymp \ m^{-r}(\log m)^{(d+\gamma_*)r}(\log\log m)^{\tau_*r} .
$$ Since $\varrho_m$ is non-increasing in $m$, \eqref{main} gives
$$
\varrho_m(\bW^r_p, L_p) \ \le \ \varrho_{M_n}(\bW^r_p, L_p) \ \lesssim \ m^{-r}(\log m)^{(d+\gamma_*)r + \frac32(d-1)(1 - 2/p)}(\log\log m)^{(d-1)(1-2/p) + \tau_*r},
$$
which is \eqref{main-rate}. 

{\it Proof of the range in Remark \ref{rem:compare}.} The exponent $dr + \varepsilon(p,d,r)$ of $\log m$ in \eqref{main-rate} is smaller than $(d-1)(r + 1/2)$ if and only if $r + \varepsilon(p,d,r) < (d-1)/2$, which is \eqref{improvement-condition}; then the power of $\log\log m$ is absorbed. Dividing by $(d-1)/2$, \eqref{improvement-condition} is equivalent to
$$
\frac{2r}{d-1} + 3r(p-2) + 3\Big(1 - \frac2p\Big) \ < \ 1 .
$$
The left-hand side is strictly increasing in $p$ and tends to $2r/(d-1)$ as $p \to 2$, which is less than $1$ if $d > 2r + 1$.
\hfill
\endproof

\section{Weighted least squares at sparsified random points}
\label{Sparsified}

In this section we prove Theorem \ref{thm:sparse} and Corollary \ref{cor:sparse}, following the scheme described in Section~\ref{Introduction} ({\it Methods}). The random points of Sections \ref{RandomLS}--\ref{Stability} are replaced by weighted points selected from a larger random set. The selection has to preserve three properties used there: the closeness of the Gram matrix to the identity (the event $\mathcal E_1$), the control of the tails (the event $\mathcal E_3$) and the localization (Lemma \ref{lemma:counting}). The first two are preserved by sparsifying the trigonometric system and the tails together, and the third one by adding the Haar functions of the dyadic rectangles. Then the proofs of Sections \ref{RandomLS}--\ref{Stability} apply, without the factor $\log|Q_n|$. We use the deterministic theorem of \cite{CNW2016}, since it directly gives the additive error needed for the shrinking tolerance $\delta$ in $L_p$, $p > 2$; the related constructive sparsification of \cite[Theorem 3 and Theorem 21 (Algorithm 1)]{CDKU2026} is obtained by a modification of the method of \cite{BSS2012} with random proposals, and the idea of controlling an upper frame bound which includes the tails by a trace is also the basis of \cite{CDKU2026}. The constant-distortion subsampling of \cite{BSU2023} is not sufficient for our purpose, since we need a precision $\delta$ which is polynomially small in $n$.

\subsection{Weighted least squares and the selection of the points}

\noindent
{\it Weighted least squares.} Let $X = (\bx^i)_{i \in J}$ be points of $\TTd$ and let $\lambda = (\lambda_i)_{i \in J}$ be weights with $\lambda_i > 0$.  We denote by $\nu_\lambda$ the measure on $J$ with $\nu_\lambda(\{i\}) = \lambda_i$, so that 
$$
\|\ba\|_{L_p(\nu_\lambda)} = \Bigg(\sum_{i \in J}\lambda_i|a_i|^p\Bigg)^{1/p},
$$
 and put
$$
H_\lambda := \sum_{i \in J}\lambda_i\be(\bx^i)\be(\bx^i)^*,
\qquad
B_\lambda\ba := \sum_{i \in J}\lambda_ia_iD_{Q_n}(\cdot - \bx^i),
\qquad
\Vv_\lambda\ba := \sum_{i \in J}\lambda_ia_i\Psi_n(\cdot - \bx^i),
$$
and $T_\lambda t := B_\lambda\big((t(\bx^i))_{i \in J}\big)$, $t \in \Tq$,
where $\be(\bx) := (\overline{e_\bk(\bx)})_{\bk \in Q_n}$. If $H_\lambda$ is invertible, the weighted least squares operator
$$
A_\lambda g := \operatorname*{argmin}_{t \in \Tq}\sum_{i \in J}\lambda_i|g(\bx^i) - t(\bx^i)|^2
$$
reproduces $\Tq$, the matrix of $T_\lambda$ in the basis $\{e_\bk\}_{\bk \in Q_n}$ is $H_\lambda$, and exactly as in Section \ref{Reduction},
\begin{equation} \label{factorization-w}
A_\lambda\ba \ = \ T_\lambda^{-1}B_\lambda\ba \ = \ T_\lambda^{-1}\SQ(\Vv_\lambda\ba), \quad \ba \in \CC^J,
\end{equation}
and
\begin{equation} \label{reduction-w}
\sup_{f \in \bW^r_p}\|f - A_\lambda f\|_p \ \le \ C2^{-rn} + \|A_\lambda\|_{L_p(\nu_\lambda) \to L_p}\sup_{f \in \bW^r_p}\big\|\big(f(\bx^i) - P_nf(\bx^i)\big)_{i \in J}\big\|_{L_p(\nu_\lambda)} .
\end{equation}

\noindent
{\it Stable rank sparsification.} We use the following  result of \cite{CNW2016} (Theorem 5 in the full version, arXiv:1507.02268).

\begin{lemma} \label{lemma:CNW}
There is an absolute constant $C_5$ such that the following holds. Let $F$ be a real $M \times D$ matrix with $\|F\|^2 \le 1$ and $\|F\|_F^2 \le k_0$, where $\|\cdot\|$ is the spectral norm and 
$$\|F\|_F := \Bigg(\sum_{i=1}^M\sum_{j=1}^D|F_{ij}|^2\Bigg)^{1/2} = ({\rm tr}\,F^TF)^{1/2}$$
 is the Frobenius norm, and let $0 < \eta < 1$. Then there is a real diagonal $M \times M$ matrix $S$ with at most $C_5k_0\eta^{-2}$ nonzero entries such that
$$
\|(SF)^T(SF) - F^TF\| \ \le \ \eta .
$$
Such a matrix $S$ can be computed by a deterministic polynomial-time algorithm.
\end{lemma}

\noindent
{\it The construction.} Let $n' := n + d$, $N' := |Q_{n'}|$, and let $w_\bk$ be the weights of the event $\mathcal E_3$ (for the level $n$). Fix $a_r > 2r/(2r - 1)$ and put $n_1 := \lceil a_rn\rceil$. Since $|\rho(\bs)| = 2^{|\bs|_1}$ and the number of $\bs$ with $|\bs|_1 = j$ is at most $(j+1)^{d-1}$,
\begin{equation} \label{R_{n_1}}
R_{n_1} \ := \ \sum_{\bk \notin Q_{n_1}}w_\bk^2 \ \le \ 2^{2rn}\sum_{j > n_1}(j+1)^{d-1}2^{-(2r-1)j} \ \le \ C2^{2rn}(n_1+1)^{d-1}2^{-(2r-1)n_1} \ \le \ 1
\end{equation}
for every sufficiently large $n$.

\noindent
{\it The hyperbolic Haar system.} Let $h_0 :\equiv 1$ on $\TT = [0,1)$, and for $k \in \NN$ and $l = 0, \ldots, 2^{k-1} - 1$, let
$$
h_{k,l} := 2^{(k-1)/2}\big(\chi_{I_{k,2l}} - \chi_{I_{k,2l+1}}\big),
\qquad
I_{k,j} := [j2^{-k}, (j+1)2^{-k}).
$$
For $a \in \NN_0$, let $\Bb_a := \{h_0\}$ if $a = 0$, and $\Bb_a := \{h_{a,l}: 0 \le l < 2^{a-1}\}$ if $a \ge 1$. The functions of $\bigcup_{a' \le a}\Bb_{a'}$ form an orthonormal basis of the space of functions on $\TT$ which are constant on the dyadic intervals of length $2^{-a}$, and since exactly one function of $\Bb_a$ does not vanish at a given point,
$$
\sum_{h \in \Bb_a}|h(t)|^2 \ = \ |\Bb_a| \ = \ 2^{\max\{a - 1, 0\}}, \quad t \in \TT .
$$
For $\ba \in \NN_0^d$, let $\Bb_\ba$ be the set of the functions $h(\bx) = \prod_{j=1}^dh^{(j)}(x_j)$ with $h^{(j)} \in \Bb_{a_j}$, and let $\Bb^{(n)} := \bigcup_{|\ba|_1 \le n}\Bb_\ba$. Then $\Bb^{(n)}$ is an orthonormal system of real functions in $L_2(\TTd)$ with
$$
D_n \ := \ |\Bb^{(n)}| \ = \ \sum_{|\ba|_1 \le n}\prod_{j=1}^d2^{\max\{a_j - 1, 0\}} \ \le \ \sum_{|\ba|_1 \le n}2^{|\ba|_1} \ = \ N,
$$
and
\begin{equation} \label{Haar-Christoffel}
\|\bbeta(\bx)\|_2^2 \ = \ D_n, \quad \bx \in \TTd, \qquad \bbeta(\bx) := \big(h(\bx)\big)_{h \in \Bb^{(n)}} \in \RR^{D_n} .
\end{equation}
For random points, the localization arguments of Sections \ref{LP} and \ref{Stability} use the numbers of points in dyadic rectangles (Lemma \ref{lemma:counting}). For weighted points, we control instead the weighted masses of the dyadic rectangles of area at least $2^{-n}$, by including the following Haar functions in the sparsification.
Let $\Dd_n$ be the family of the dyadic rectangles $R = \prod_{j=1}^dI_{a_j,l_j}$ with $|\ba|_1 \le n$ and $0 \le l_j < 2^{a_j}$ (with $I_{0,0} = \TT$). For $R \in \Dd_n$, the indicator $\chi_R$ is a product of functions of $x_j$ which are constant on the dyadic intervals of length $2^{-a_j}$, and hence it belongs to the linear span of $\bigcup_{\ba' \le \ba}\Bb_{\ba'} \subset \Bb^{(n)}$. The system $\Bb^{(n)}$ is the Haar case of the hyperbolic wavelet systems of DeVore, Konyagin and Temlyakov \cite{DKT1998}; here we use it only to control the masses $\mu_\lambda(R)$ of the rectangles $R \in \Dd_n$.

\noindent
{\it The event $\mathcal E_4(\delta)$:} 
$$\|M^{-1}\sum_{i=1}^M\bbeta(\bx^i)\bbeta(\bx^i)^T - I\| \le \delta.$$
 
 If $\bx^1, \ldots, \bx^M$ are independent and uniformly distributed, then $\mathbb E\,\bbeta(\bx^i)\bbeta(\bx^i)^T = I$, and by \eqref{Haar-Christoffel} and $D_n \le N$, the proof of Lemma \ref{lemma:events}(i) gives $\mathbb P(\mathcal E_4(\delta)) \ge 1 - 2N^{-1}$ if $M \ge C_2\delta^{-2}N\log N$.

The following lemma gives, for the selected weighted points, the analogs of the events $\mathcal E_1$ (part (ii)) and $\mathcal E_3$ (part (v)), and of Lemma \ref{lemma:counting} (parts (iii) and (iv)).

\begin{lemma} \label{lemma:sparse-points}
Let $0 < \delta \le 1/4$ with $\delta^{-2} \le n^{C_6}$ for a constant $C_6$, let $n$ be sufficiently large, and let $X_0 = (\bx^1, \ldots, \bx^{M_0})$ be points such that $\|H_0 - I\| \le \delta/4$ (the event $\mathcal E_1(\delta/4)$ for $Q_{n'}$), where 
$$H_0 := M_0^{-1}\sum_{i=1}^{M_0}\be'(\bx^i)\be'(\bx^i)^*$$
 and $\be'(\bx) := (\overline{e_\bk(\bx)})_{\bk \in Q_{n'}}$. Assume that $\mathcal E_3$ and $\mathcal E_4(\delta/4)$  hold, with $M_0 \le C\delta^{-2}N'\log N'$. Then there are $J \subset \{1, \ldots, M_0\}$ and weights $\lambda=(\lambda_i)_{i \in J}$ with $\lambda_i > 0$, $i \in J$, which can be computed from $X_0$ by a deterministic polynomial-time algorithm, such that
\begin{itemize}
\item[(i)] $|J| \le C\delta^{-2}N'$;
\item[(ii)] $\|H'_\lambda - I\| \le \delta$ for
$$
H'_\lambda := \sum_{i \in J}\lambda_i\be'(\bx^i)\be'(\bx^i)^*;
$$
in particular, $\|H_\lambda - I\| \le \delta$ and
$$
\sum_{i \in J}\lambda_i|t(\bx^i)|^2 \ \le \ (1 + \delta)\|t\|_2^2, \quad t \in \mathcal T(Q_{n+d});
$$
\item[(iii)] $\mu_\lambda(R) \le (1 + \delta)|R|$ for every $R \in \Dd_n$, where $\mu_\lambda(E) := \sum_{i \in J, \, \bx^i \in E}\lambda_i$ for $E \subset \TTd$;
\item[(iv)] for every $\bu \in \NN_0^d$ with $|\bu|_1 \le n$,
$$
\sup_{\bz \in \TTd}\sum_{i \in J}\lambda_i\prod_{j=1}^d\big(1 + 2^{u_j}|z_j - x^i_j|\big)^{-d-1} \ \le \ C2^{-|\bu|_1};
$$
\item[(v)] for every finitely supported sequence $(a_\bk)_{\bk \in \ZZd}$,
$$
\sum_{i \in J}\lambda_i\Bigg|\sum_{\bk \in \ZZd}w_\bk a_\bk e_\bk(\bx^i)\Bigg|^2 \ \le \ 8\sum_{\bk \in \ZZd}|a_\bk|^2 .
$$
\end{itemize}
\end{lemma}

\noindent
{\it Idea of the proof.} \ 
We apply Lemma \ref{lemma:CNW} to the matrix whose rows are vectors $\bz_i$, $i = 1, \ldots, M_0$, consisting of three blocks: the trigonometric vectors $(e_\bk(\bx^i))_{\bk \in Q_{n'}}$, normalized such that their Gram matrix is the identity; the weighted tails $(w_\bk e_\bk(\bx^i))_{\bk \in Q_{n_1} \setminus Q_{n'}}$; and the Haar vectors $\bbeta(\bx^i)$, also normalized. By $\mathcal E_1(\delta/4)$, $\mathcal E_3$ and $\mathcal E_4(\delta/4)$, the sum of the matrices $\bz_i\bz_i^T$ has the spectral norm at most $4$ and the trace $O(N')$, and Lemma \ref{lemma:CNW} gives $O(\delta^{-2}N')$ weighted points for which this sum changes by at most $\delta/8$ in the spectral norm. Each block of the resulting inequality gives one of the properties: the first block gives (ii), the first two blocks together with \eqref{R_{n_1}} give (v), and the third one gives (iii), since every indicator $\chi_R$, $R \in \Dd_n$, belongs to the span of $\Bb^{(n)}$; (iv) follows from (iii) by covering. The selection is deterministic conditionally on $X_0$ and polynomial in $|Q_n|$ (in a model of real arithmetic; we do not analyze bit complexity or finite precision). The details are given in Appendix \ref{AppendixB}.

\subsection{Stability for the weighted points}

In the rest of this section, let 
$2 < p < \infty$, $q := 2 + \log n$, let $\varepsilon_p$, $\gamma_*$ and $\tau_*$ be as in \eqref{sparse-exponents}, and
\begin{equation} \label{sparse-parameters}
\delta^{-2} := C_7n^{\gamma_*}(\log n)^{\tau_*},
\end{equation}
with a constant $C_7 \ge 16$ depending only on $d$, $p$ and $r$, chosen in Lemma \ref{lemma:sparse-stability}. Let $X = (\bx^i)_{i \in J}$, $\lambda$ be given by Lemma \ref{lemma:sparse-points} with this $\delta$. By Lemma \ref{lemma:sparse-points}(iv) with $\bu = (\bell, n - |\bell|_1)$ and by \eqref{decayV_l} with $L = d + 1$, there is a constant $C_{10}$ depending only on $d$ and $\eta_0$ such that
\begin{equation} \label{loc-w}
\sup_{\by \in \TTd}\sum_{i \in J}\lambda_i|\Psi_{n,\bell}(\bx^i - \by)| \ \le \ C_{10}
\quad \text{for all} \ \bell \in \NN_0^{d-1}, \ |\bell|_1 \le n .
\end{equation}

\begin{lemma} \label{lemma:sparse-stability}
If $C_7$ in \eqref{sparse-parameters} is large enough and $n$ is sufficiently large, then 
$$
K_p := \|T_\lambda^{-1}\|_{(\Tq, L_p) \to (\Tq, L_p)} \le 2,
$$
and
$$
\|\Vv_\lambda\|_{L_p(\nu_\lambda) \to L_p} \ \le \ C(\log n)^{(d-1){\varepsilon_p}}n^{(d-1){\varepsilon_p}/2} .
$$
\end{lemma}

\begin{proof}
{\it Step 1: discretization.} The proof of Lemma \ref{lemma:RDI-q}, with the sums $M^{-1}\sum_{i=1}^M$ replaced by $\sum_{i \in J}\lambda_i$ and with \eqref{loc-w} in place of Lemma \ref{lemma:counting}, gives for $1 \le q < \infty$ and $t \in \Tq$
$$
\Bigg(\sum_{i \in J}\lambda_i|t(\bx^i)|^q\Bigg)^{1/q} \ \le \ C(n+1)^{d-1}\|t\|_q .
$$

{\it Step 2: the operator $\Vv_\lambda$ in $L_q$ and in $L_2$.} For
$$
\Vv_{\lambda,\bell}\ba := \sum_{i \in J}\lambda_ia_i\Psi_{n,\bell}(\cdot - \bx^i),
$$
the norm from $L_1(\nu_\lambda)$ to $L_1$ is at most $\|\Psi_{n,\bell}\|_1 \le C$, and by \eqref{loc-w} the norm from $L_\infty(\nu_\lambda)$ to $L_\infty$ is at most $C_{10}$. By the Riesz--Thorin theorem and the proof of \eqref{VX-q} (Lemma \ref{lemma:LP1} and Minkowski's inequality in $L_{q/2}$, which need $q \ge 2$),
$$
\|\Vv_\lambda\|_{L_q(\nu_\lambda) \to L_q} \ \le \ (Cq)^{d-1}(n+1)^{(d-1)/2} .
$$
Since $0 \le \hat\Psi_n \le 1$ and $\hat\Psi_n = 0$ outside $Q_{n+d}$, by Parseval's identity, the Cauchy--Schwarz inequality and Lemma \ref{lemma:sparse-points}(ii),
$$
\|\Vv_\lambda\ba\|_2^2 \ \le \ \sup_{\|\bb\|_2 \le 1}\Bigg|\sum_{i \in J}\lambda_ia_i\overline{\sum_{\bk \in Q_{n+d}}b_\bk e_\bk(\bx^i)}\Bigg|^2 \ \le \ (1 + \delta)\|\ba\|_{L_2(\nu_\lambda)}^2 .
$$

{\it Step 3: the operator $\tilde E$ in $L_q$.} Let $\tilde E\varphi := T_\lambda(\SQ\varphi) - \SQ\varphi$, i.e., $\tilde E = (T_\lambda - I)\SQ$. As in the proof of Lemma \ref{lemma:E-q}, by \eqref{factorization-w}, Lemma \ref{lemma:SQ-q} and Steps 1 and 2,
\begin{equation} \label{Lambda-w}
\begin{aligned}
\|\tilde E\|_{L_q \to L_q}
& \ \le \ (Cq)^{3d-2}\Big((Cq)^{d-1}(n+1)^{\frac{d-1}{2}}\,C(n+1)^{d-1} + 1\Big)(Cq)^{3d-2}
\\
& \ \le \ \Lambda''_n \ := \ C_8q^{7d-5}(n+1)^{\frac32(d-1)},
\end{aligned}
\end{equation}
where $C_8$ does not depend on $C_7$ and $\delta$.

{\it Step 4: stability.} By Lemma \ref{lemma:sparse-points}(ii), $\|\tilde E\|_{L_2 \to L_2} \le \|H_\lambda - I\| \le \delta$. Let $1/p = \theta/2 + (1 - \theta)/q$. As in the proof of Lemma \ref{lemma:Kp}, it is sufficient to show that $\delta^\theta(\Lambda''_n)^{1-\theta} \le 1/2$, i.e.,
$$
\delta^{-2} \ \ge \ 4^{1/\theta}(\Lambda''_n)^{2(1-\theta)/\theta},
$$
and, as in that proof (for $q \ge 2p$),
$$
4^{1/\theta}(\Lambda''_n)^{2(1-\theta)/\theta} \ \le \ 4^pC(\Lambda''_n)^{p-2} \ \le \ C_9n^{\frac32(d-1)(p-2)}(\log n)^{(7d-5)(p-2)} \ = \ C_9n^{\gamma_*}(\log n)^{\tau_*},
$$
with $C_9$ independent of $C_7$. Since $\Lambda''_n$ does not depend on $\delta$, it is sufficient to choose $C_7 \ge \max\{16, C_9\}$. Then 
$$\|E_\lambda\|_{(\Tq, L_p) \to (\Tq, L_p)} \le \|\tilde E\|_{L_p \to L_p} \le 1/2$$
 for $E_\lambda := T_\lambda - I$, and $K_p \le 2$ by the Neumann series.

{\it Step 5: the operator $\Vv_\lambda$ in $L_p$.} By Step 2 and the Riesz--Thorin theorem between $L_2(\nu_\lambda)$ and $L_q(\nu_\lambda)$, with $1 - \theta = {\varepsilon_p}(1 + 2/\log n)$ as in the proof of \eqref{VX-p},
$$
\|\Vv_\lambda\|_{L_p(\nu_\lambda) \to L_p} \ \le \ 2\big((Cq)^{d-1}(n+1)^{(d-1)/2}\big)^{1-\theta} \ \le \ C(\log n)^{(d-1){\varepsilon_p}}n^{(d-1){\varepsilon_p}/2},
$$
since $n^{(1-\theta)/2}$ and $(Cq)^{1-\theta}$ exceed $n^{{\varepsilon_p}/2}$ and $(\log n)^{\varepsilon_p}$ only by bounded factors.
\hfill
\end{proof}

\subsection{Proofs of Theorem \ref{thm:sparse} and Corollary \ref{cor:sparse}}

\noindent
{\it Proof of Theorem \ref{thm:sparse}.} Let $n$ be sufficiently large and $\delta$ as in \eqref{sparse-parameters}. Let $X_0$ consist of $M_0 := \lceil 16C_2\delta^{-2}N'\log N'\rceil$ independent uniformly distributed points; this is the integer $M_0$ in Theorem~\ref{thm:sparse}. By Lemma \ref{lemma:events} (applied with $Q_{n'}$ for $\mathcal E_1(\delta/4)$; note that $N' \asymp N$) and the bound of $\mathbb P(\mathcal E_4(\delta/4))$ above (note that $M_0 \ge 16C_2\delta^{-2}N\log N$), the events $\mathcal E_1(\delta/4)$ for $Q_{n'}$, $\mathcal E_3$ and $\mathcal E_4(\delta/4)$ hold with probability at least $1 - 2N'^{-1} - N^{-1} - 2N^{-1} \ge 1 - 5N^{-1}$. Assume that they hold, and let $X = (\bx^i)_{i \in J}$, $\lambda$ be given by Lemma \ref{lemma:sparse-points}; this selection is deterministic. By Lemma \ref{lemma:sparse-points}(i), the number of points is
$$
|J| \ \le \ C\delta^{-2}N' \ \le \ C|Q_n|\,n^{\gamma_*}(\log n)^{\tau_*}.
$$
By Lemma \ref{lemma:sparse-points}(ii), $H_\lambda$ is invertible. By Lemma \ref{lemma:sparse-points}(v) and the proof of Theorem \ref{thm:tails} with $\nu_\lambda$ in place of $\mu_M$ (the $L_\infty(\nu_\lambda)$-endpoint is unchanged, and the $L_2(\nu_\lambda)$-endpoint follows from (v) with $\beta = 8$),
$$
\sup_{f \in \bW^r_p}\big\|\big(f(\bx^i) - P_nf(\bx^i)\big)_{i \in J}\big\|_{L_p(\nu_\lambda)} \ \le \ Cn^{(d-1){\varepsilon_p}}2^{-rn}.
$$
By \eqref{factorization-w}, \eqref{S_Q} and Lemma \ref{lemma:sparse-stability},
$$
\|A_\lambda\|_{L_p(\nu_\lambda) \to L_p} \ \le \ C(p)K_p\|\Vv_\lambda\|_{L_p(\nu_\lambda) \to L_p} \ \le \ C(\log n)^{(d-1){\varepsilon_p}}n^{(d-1){\varepsilon_p}/2} .
$$
Since $\frac{d-1}{2} + (d - 1) = \tfrac32(d-1)$, \eqref{reduction-w} gives \eqref{main-sparse}.
\hfill
\endproof

\medskip
\noindent
{\it Proof of Corollary \ref{cor:sparse}.} For $m$ sufficiently large, let $n$ be the largest integer with $C2^nn^{d-1+\gamma_*}(\log n)^{\tau_*} \le m$, where $C$ is such that the number of points in Theorem \ref{thm:sparse} is at most $C2^nn^{d-1+\gamma_*}(\log n)^{\tau_*}$. Since consecutive values of this bound have bounded ratios, $m \asymp 2^nn^{d-1+\gamma_*}(\log n)^{\tau_*}$, $n \asymp \log m$, and
$$
2^{-rn} \ \asymp \ m^{-r}(\log m)^{(d-1+\gamma_*)r}(\log\log m)^{\tau_*r}.
$$
Since $\varrho_m$ is nonincreasing in $m$, Theorem \ref{thm:sparse} gives 
$$
\varrho_m(\bW^r_p, L_p) \ \lesssim \ m^{-r}(\log m)^{(d-1+\gamma_*)r + \frac32(d-1)\varepsilon_p}(\log\log m)^{\tau_*r + (d-1)\varepsilon_p},
$$
which is \eqref{rate-sparse}. The exponent $(d-1)r + \varepsilon(p,d,r)$ of $\log m$ is smaller than $(d-1)(r + 1/2)$ if and only if $\varepsilon(p,d,r) < (d-1)/2$, i.e., by \eqref{varepsilon(p,d,r):=}, \eqref{condition-sparse} holds, and then the power of $\log\log m$ is absorbed. With $t := p - 2$, \eqref{condition-sparse} reads $3rt^2 + (6r + 2)t - 2 < 0$, which gives $p_*(r)$ in Remark \ref{rem:sharp}.
\hfill
\endproof

\appendix
\section{{Quantitative Littlewood--Paley inequalities}}
\label{Appendix}

The inequalities of this appendix are classical for fixed exponents (vector-valued Calder\'on--Zygmund theory \cite{BCP1962}, see also \cite{Gra2008}); we give the proofs in order to have constants with an explicit dependence on the exponent, which is needed in Section \ref{LP} for exponents $q \asymp \log n$; the appendix is used only there. In this appendix we prove the inequality \eqref{LP1-dual} used in the proof of Lemma \ref{lemma:LP1}{, and the inequalities used in the proof of Lemma \ref{lemma:SQ-q}}. Let $\mathcal{H}$ be a separable Hilbert space, and let $\psi_j$, $j \in \NN_0$, be as in the proof of Lemma \ref{lemma:LP1}. For a function $h \in L_1(\TT; \mathcal{H})$ and $J \in \NN_0$, we put
$$
\mathcal{S}_Jh := (\psi_j * h)_{j=0}^J, \qquad \|\mathcal{S}_Jh(t)\| := \Bigg(\sum_{j=0}^J\|(\psi_j * h)(t)\|_{\mathcal{H}}^2\Bigg)^{1/2},
$$
and $\mathcal{S}h := (\psi_j * h)_{j \in \NN_0}$, so that $\|\mathcal{S}_Jh(t)\| \uparrow \|\mathcal{S}h(t)\|$ as $J \to \infty$.

\begin{proposition} \label{prop:LP-app}
There is a constant $C$ depending only on $\eta_0$ such that for every separable Hilbert space $\mathcal{H}$ and $1 < s \le 2$,
$$
\Bigg\|\Bigg(\sum_{j \in \NN_0}\|\psi_j * h\|_{\mathcal{H}}^2\Bigg)^{1/2}\Bigg\|_{L_s(\TT)} \ \le \ \frac{C}{s - 1}\|h\|_{L_s(\TT; \mathcal{H})}.
$$
Consequently, the inequality \eqref{LP1-dual} holds.
\end{proposition}

\begin{proof}
{\it Step 1: the $L_2$-bound.} By Parseval's identity for $\mathcal{H}$-valued functions, $\sum_{j \in \NN_0}\|\psi_j * h\|_{L_2(\TT;\mathcal{H})}^2 = \sum_{k \in \ZZ}\sum_{j \in \NN_0}|\hat\psi_j(k)|^2\|\hat h(k)\|_{\mathcal{H}}^2 \le 5\|h\|_{L_2(\TT;\mathcal{H})}^2$, since $0 \le \hat\psi_j \le 1$ and every $k$ belongs to the supports of at most five functions $\hat\psi_j$. Hence, $\|\mathcal{S}_J\|_{L_2 \to L_2} \le \sqrt5$.

{\it Step 2: the kernel.} The operator $\mathcal{S}_J$ is the convolution with the kernel $K_J(t)v := (\psi_j(t)v)_{j=0}^J$, which maps $\mathcal{H}$ into $\ell_2(\{0, \ldots, J\}; \mathcal{H})$ with the norm $\|K_J(t)\| = (\sum_{j=0}^J|\psi_j(t)|^2)^{1/2}$. By the bounds of $\psi_j$ and $\psi_j'$ in the proof of Lemma \ref{lemma:LP1}, splitting the sums at $2^j \asymp |t|^{-1}$, we obtain for $0 < |t| \le 1/2$
$$
\|K_J(t)\| \ \le \ C|t|^{-1}, \qquad \|K_J'(t)\| \ \le \ \Bigg(\sum_{j \in \NN_0}|\psi_j'(t)|^2\Bigg)^{1/2} \ \le \ C|t|^{-2},
$$
uniformly in $J$. Let $I \subset \TT$ be an interval with center $c_I$ and length $|I| \le 1/4$, and let $3I$ be the interval with the same center and length $3|I|$. For $u \in I$ and $t \notin 3I$, every point $\xi$ between $u$ and $c_I$ satisfies $|t - \xi| \ge |t - c_I|/2$ (distances on $\TT$), and hence $\|K_J(t - u) - K_J(t - c_I)\| \le C|I|\,|t - c_I|^{-2}$. Integrating over $|t - c_I| \ge 3|I|/2$, we obtain
\begin{equation} \label{Hormander}
\int_{\TT \setminus 3I}\|K_J(t - u) - K_J(t - c_I)\|\,\rd t \ \le \ C, \quad u \in I .
\end{equation}

{\it Step 3: weak type $(1,1)$.} Let $h \in L_1(\TT; \mathcal{H})$ and $\lambda > 0$. If $\lambda \le 4\|h\|_{L_1(\TT;\mathcal{H})}$, then $|\{t: \|\mathcal{S}_Jh(t)\| > \lambda\}| \le 1 \le 4\|h\|_1/\lambda$. Let $\lambda > 4\|h\|_1$. Let $\mathcal I_\lambda$ be the family of the maximal dyadic subintervals $I$ of $\TT = [0,1)$ with $|I|^{-1}\int_I\|h\| > \lambda$. This family is at most countable, its intervals are pairwise disjoint, and $\lambda < |I|^{-1}\int_I\|h\| \le 2\lambda$ for every $I \in \mathcal I_\lambda$. Moreover,
$$
\sum_{I \in \mathcal I_\lambda}|I| \ \le \ \frac{\|h\|_1}{\lambda},
$$
and in particular $|I| < 1/4$ for every $I \in \mathcal I_\lambda$. Put 
$$
\Omega_\lambda := \bigcup_{I \in \mathcal I_\lambda}I,
\qquad
\Omega^*_\lambda := \bigcup_{I \in \mathcal I_\lambda}3I .
$$
We put $g := h$ outside $\Omega_\lambda$, $g := |I|^{-1}\int_Ih$ on $I$ for $I \in \mathcal I_\lambda$, and $b_I := (h - |I|^{-1}\int_Ih)\chi_I$, $I \in \mathcal I_\lambda$. Then 
$$
h = g + \sum_{I \in \mathcal I_\lambda}b_I,
$$
$\|g(t)\|_{\mathcal{H}} \le 2\lambda$ for almost every $t$ (by the Lebesgue differentiation theorem outside $\Omega_\lambda$), $\|g\|_1 \le \|h\|_1$, $\int_Ib_I = 0$ and 
$$
\sum_{I \in \mathcal I_\lambda}\|b_I\|_1 \ \le \ 2\|h\|_1 .
$$
By Step 1,
$$
|\{\|\mathcal{S}_Jg\| > \lambda/2\}| \ \le \ \frac{4}{\lambda^2}\cdot5\|g\|_{L_2(\TT;\mathcal{H})}^2 \ \le \ \frac{20}{\lambda^2}\|g\|_\infty\|g\|_1 \ \le \ \frac{40}{\lambda}\|h\|_1 .
$$
Further, $|\Omega^*_\lambda| \le 3\|h\|_1/\lambda$. For $I \in \mathcal I_\lambda$ and $t \notin 3I$, since $\int_Ib_I = 0$,
$$
\mathcal{S}_Jb_I(t) = \int_I\big[K_J(t - u) - K_J(t - c_I)\big]b_I(u)\,\rd u,
$$
and by \eqref{Hormander}, $\int_{\TT \setminus 3I}\|\mathcal{S}_Jb_I(t)\|\,\rd t \le C\|b_I\|_1$. Since $\sum_{I \in \mathcal I_\lambda}\|b_I\|_1 \le 2\|h\|_1 < \infty$, the series $\sum_{I \in \mathcal I_\lambda}b_I$ converges in $L_1(\TT;\mathcal H)$. Since the kernel of $\mathcal S_J$ is bounded for fixed $J$, the operator $\mathcal S_J$ is bounded on $L_1(\TT;\mathcal H)$, and hence
$$
\mathcal S_J\Big(\sum_{I \in \mathcal I_\lambda}b_I\Big) \ = \ \sum_{I \in \mathcal I_\lambda}\mathcal S_Jb_I .
$$
Therefore,
$$
\Bigg|\Bigg\{t \notin \Omega^*_\lambda: \ \Bigg\|\mathcal{S}_J\Bigg(\sum_{I \in \mathcal I_\lambda}b_I\Bigg)(t)\Bigg\| > \frac\lambda2\Bigg\}\Bigg| \ \le \ \frac{2}{\lambda}\sum_{I \in \mathcal I_\lambda}C\|b_I\|_1 \ \le \ \frac{C}{\lambda}\|h\|_1 .
$$
Altogether, $|\{\|\mathcal{S}_Jh\| > \lambda\}| \le C\|h\|_1/\lambda$ with $C$ independent of $J$ and $\mathcal{H}$, and by the monotone convergence $\|\mathcal{S}_Jh\| \uparrow \|\mathcal{S}h\|$, the same holds for $\mathcal{S}$.

{\it Step 4: interpolation.} The operator $h \mapsto \|\mathcal{S}h(\cdot)\|$ is sublinear, of weak type $(1,1)$ with a constant $A_1$ and of strong type $(2,2)$ with the constant $A_2 = \sqrt5$. By the Marcinkiewicz interpolation theorem with the explicit constant (see, e.g., \cite[Theorem 1.3.2]{Gra2008}; its proof applies verbatim to sublinear operators on $\mathcal{H}$-valued functions, since it uses only the splitting $h = h\chi_{\{\|h\| > c\lambda\}} + h\chi_{\{\|h\| \le c\lambda\}}$), for $1 < s < 2$,
$$
\|\mathcal{S}h\|_{L_s} \ \le \ 2\Big(\frac{s}{s - 1} + \frac{s}{2 - s}\Big)^{1/s}A_1^{2/s - 1}A_2^{2 - 2/s}\|h\|_{L_s(\TT;\mathcal{H})} .
$$
For $1 < s \le 3/2$, the right-hand side is at most $C(s - 1)^{-1/s}\|h\|_s \le C(s - 1)^{-1}\|h\|_s$. In particular, $\|\mathcal{S}\|_{L_{3/2} \to L_{3/2}} \le C$. Since $\mathcal{S}$ is linear (with values in $\ell_2(\NN_0; \mathcal{H})$), the Riesz--Thorin theorem for $L_p$-spaces of Hilbert space valued functions (see, e.g., \cite[Theorem 5.1.2]{BL1976}) between $s = 3/2$ and $s = 2$ gives $\|\mathcal{S}\|_{L_s \to L_s} \le C$ for $3/2 \le s \le 2$. This proves the first claim.

{\it Step 5: iteration.} Let $h \in L_s(\TTd)$. For $j = 1, \ldots, d - 1$, let 
$$F^{(j)} := (\psi_{\ell_1} *_1 \cdots \psi_{\ell_j} *_j h)_{(\ell_1, \ldots, \ell_j) \in \NN_0^j},$$
 where $*_i$ denotes the convolution in the variable $z_i$, and $F^{(0)} := h$. Then $F^{(j)} = \mathcal{S}F^{(j-1)}$, where $\mathcal{S}$ acts in the variable $z_j$ on functions with values in $\mathcal{H} := \ell_2(\NN_0^{j-1})$. Applying the first claim for almost every fixed value of the other variables and integrating (Fubini's theorem), we obtain $$\|\,\|F^{(j)}\|_{\ell_2(\NN_0^j)}\|_{L_s(\TTd)} \le C(s-1)^{-1}\|\,\|F^{(j-1)}\|_{\ell_2(\NN_0^{j-1})}\|_{L_s(\TTd)}.$$
 Since $$\|F^{(d-1)}\|_{\ell_2(\NN_0^{d-1})} = \Bigg(\sum_{\bell \in \NN_0^{d-1}}|\psi_\bell *' h|^2\Bigg)^{1/2},$$ this proves \eqref{LP1-dual}.
\hfill
\end{proof}

{
\noindent
{\it Littlewood--Paley inequalities for $q \ge 2$ with explicit constants.} In the rest of this appendix, we prove the inequalities used in the proof of Lemma \ref{lemma:SQ-q}. We denote by $\Pp$ the Riesz projection 
$$\Pp h := \sum_{k \ge 0}\hat h(k)e_k$$
 on $\TT$. For $1 < q < \infty$, $\|\Pp\|_{L_q \to L_q} = 1/\sin(\pi/q)$ \cite{HV2000}; in particular, $\|\Pp\|_{L_q \to L_q} \le q/2$ for $q \ge 2$, since $\sin x \ge 2x/\pi$ for $0 \le x \le \pi/2$. (Any bound $Cq$ is sufficient below.)

\begin{lemma} \label{lemma:MZ}
Let $1 \le q < \infty$, $k \in \NN$, and let $T$ be a bounded {(complex)} linear operator on $L_q(\TT^k)$ {(of complex-valued functions)}. Then for every countable family $(h_j)_{j \in J}$ of functions in $L_q(\TT^k)$,
$$
\Bigg\|\Bigg(\sum_{j \in J}|Th_j|^2\Bigg)^{1/2}\Bigg\|_q \ \le \ \|T\|_{L_q \to L_q}\Bigg\|\Bigg(\sum_{j \in J}|h_j|^2\Bigg)^{1/2}\Bigg\|_q .
$$
\end{lemma}

\begin{proof}
This is a theorem of Marcinkiewicz and Zygmund \cite{MZ1939}; we give the short proof with Gaussian random variables. By the monotone convergence theorem, we may assume that $J$ is finite. Let $(g_j)_{j \in J}$ be independent standard complex Gaussian random variables, $\mathbb{E}|g_j|^2 = 1$. By the rotation invariance of the standard Gaussian measure on $\CC^J$, for every $\ba \in \CC^J$ the random variable $\sum_{j \in J}a_jg_j$ has the same distribution as $\|\ba\|_{\ell_2}g_1$, and hence
$$
\mathbb{E}\Bigg|\sum_{j \in J}a_jg_j\Bigg|^q \ = \ \gamma_q^q\|\ba\|_{\ell_2}^q,
\qquad
\gamma_q := \big(\mathbb{E}|g_1|^q\big)^{1/q}.
$$
By Fubini's theorem and the linearity of $T$,
\begin{align*}
\gamma_q^q\int_{\TT^k}\Bigg(\sum_{j \in J}|Th_j|^2\Bigg)^{q/2}
& \ = \ \mathbb{E}\Bigg\|T\Bigg(\sum_{j \in J}g_jh_j\Bigg)\Bigg\|_q^q
\ \le \ \|T\|^q\,\mathbb{E}\Bigg\|\sum_{j \in J}g_jh_j\Bigg\|_q^q
\\
& \ = \ \|T\|^q\gamma_q^q\int_{\TT^k}\Bigg(\sum_{j \in J}|h_j|^2\Bigg)^{q/2}.
\end{align*}
\hfill
\end{proof}

\begin{lemma} \label{lemma:partial-sums}
Let $2 \le q < \infty$. For every countable family $(h_j)_{j \in J}$ of functions in $L_q(\TT)$ and all families $(L_j)_{j \in J}$ and $(s_j)_{j \in J}$ of nonnegative integers,
$$
\Bigg\|\Bigg(\sum_{j \in J}|S_{L_j}h_j|^2\Bigg)^{1/2}\Bigg\|_q \ \le \ q\,\Bigg\|\Bigg(\sum_{j \in J}|h_j|^2\Bigg)^{1/2}\Bigg\|_q,
$$
$$
\Bigg\|\Bigg(\sum_{j \in J}|\Delta_{s_j}h_j|^2\Bigg)^{1/2}\Bigg\|_q \ \le \ 2q\,\Bigg\|\Bigg(\sum_{j \in J}|h_j|^2\Bigg)^{1/2}\Bigg\|_q .
$$
\end{lemma}

\begin{proof}
For $L \in \NN_0$, we have
$$
S_Lh \ = \ e_{-L}\,\Pp(e_Lh) - e_{L+1}\,\Pp(e_{-L-1}h),
$$
since the first term has the Fourier coefficients $\hat h(k)$ for $k \ge -L$ and $0$ otherwise, and the second one has $\hat h(k)$ for $k \ge L + 1$ and $0$ otherwise. Hence, $|S_{L_j}h_j| \le |\Pp(e_{L_j}h_j)| + |\Pp(e_{-L_j-1}h_j)|$. By Minkowski's inequality and Lemma \ref{lemma:MZ} with $T = \Pp$, applied to the families $(e_{L_j}h_j)$ and $(e_{-L_j-1}h_j)$, which have the same pointwise $\ell_2$-norm as $(h_j)$, we obtain the first inequality with the constant $2\|\Pp\|_{L_q \to L_q} \le q$. The second one follows from the first one, since $\Delta_s$ is the difference of two partial sums (or one partial sum if $s = 0$).
\hfill
\end{proof}

\begin{lemma} \label{lemma:smooth-q}
There is a constant $C$ depending only on $\eta_0$ such that for every separable Hilbert space $\mathcal H$, $2 \le q < \infty$ and $h \in L_q(\TT; \mathcal H)$,
$$
\Bigg\|\Bigg(\sum_{j \in \NN_0}\|\psi_j * h\|_{\mathcal H}^2\Bigg)^{1/2}\Bigg\|_{L_q(\TT)} \ \le \ Cq\,\|h\|_{L_q(\TT;\mathcal H)} .
$$
\end{lemma}

\begin{proof}
We first prove the dual inequality: for $1 < s \le 2$ and $g = (g_j)_{j \in \NN_0}$ with finitely many nonzero $g_j \in L_s(\TT; \mathcal H)$,
\begin{equation} \label{synthesis-s}
\Bigg\|\sum_{j \in \NN_0}\psi_j * g_j\Bigg\|_{L_s(\TT;\mathcal H)} \ \le \ \frac{C}{s - 1}\Bigg\|\Bigg(\sum_{j \in \NN_0}\|g_j\|_{\mathcal H}^2\Bigg)^{1/2}\Bigg\|_{L_s(\TT)} .
\end{equation}
{It is sufficient to prove \eqref{synthesis-s} for $g_j = 0$, $j > J$, with $C$ independent of $J$ and $\mathcal H$. For $J \in \NN_0$, let
$$
U_Jg \ := \ \sum_{j=0}^J\psi_j * g_j, \qquad g = (g_j)_{j=0}^J \in L_s(\TT; \ell_2^{J+1}(\mathcal H)),
$$
where $\ell_2^{J+1}(\mathcal H) := \ell_2(\{0, \ldots, J\}; \mathcal H)$. The operator $U_J$ is the convolution with the kernel $K_J^*(t): \ell_2^{J+1}(\mathcal H) \to \mathcal H$, $(v_j)_{j=0}^J \mapsto \sum_{j=0}^J\psi_j(t)v_j$, which is the adjoint of the kernel $K_J(t)$ in the proof of Proposition \ref{prop:LP-app}, since the $\psi_j$ are real. Hence, for $0 < |t| \le 1/2$,
$$
\|K_J^*(t)\| \ = \ \|K_J(t)\| \ \le \ C|t|^{-1},
\qquad
\|K_J^{*\prime}(t)\| \ = \ \|K_J'(t)\| \ \le \ C|t|^{-2},
$$
$$
\|K_J^*(t - u) - K_J^*(t - c_I)\| \ = \ \|K_J(t - u) - K_J(t - c_I)\|,
$$
so that \eqref{Hormander} holds for $K_J^*$ with the same constant, uniformly in $J$ and $\mathcal H$. By Parseval's identity and the Cauchy--Schwarz inequality,
$$
\|U_Jg\|_{L_2(\TT;\mathcal H)}^2
\ = \ \sum_{k \in \ZZ}\Bigg\|\sum_{j=0}^J\hat\psi_j(k)\hat g_j(k)\Bigg\|_{\mathcal H}^2
$$
$$
\ \le \ \sum_{k \in \ZZ}\Bigg(\sum_{j=0}^J\hat\psi_j(k)^2\Bigg)\Bigg(\sum_{j=0}^J\|\hat g_j(k)\|_{\mathcal H}^2\Bigg)
\ \le \ 5\|g\|_{L_2(\TT;\ell_2^{J+1}(\mathcal H))}^2 .
$$
We now repeat Step 3 of the proof of Proposition \ref{prop:LP-app} for $U_J$: the Calder\'on--Zygmund decomposition $g = g' + \sum_{I \in \mathcal I_\lambda}b_I$ is performed with respect to the scalar function $\|g(t)\|_{\ell_2^{J+1}(\mathcal H)}$, with the family $\mathcal I_\lambda$ of the selected dyadic intervals and the Bochner averages $|I|^{-1}\int_Ig$, $I \in \mathcal I_\lambda$. The good part satisfies $\|g'\|_\infty \le 2\lambda$ and $\|g'\|_1 \le \|g\|_1$ and is estimated by the $L_2$-bound; the bad parts have vanishing Bochner integrals, $\sum_{I \in \mathcal I_\lambda}\|b_I\|_1 \le 2\|g\|_1$, and outside $\bigcup_{I \in \mathcal I_\lambda}3I$ the integral of $\|U_Jb_I(t)\|_{\mathcal H}$ is at most $C\|b_I\|_1$ by the H\"ormander condition for $K_J^*$. Since $\sum_{I \in \mathcal I_\lambda}\|b_I\|_1 < \infty$, the series $\sum_{I \in \mathcal I_\lambda}b_I$ converges in $L_1$, and since the kernel is bounded for fixed $J$, $U_J(\sum_{I \in \mathcal I_\lambda}b_I) = \sum_{I \in \mathcal I_\lambda}U_Jb_I$. This gives the weak type $(1,1)$ bound of $g \mapsto \|U_Jg(\cdot)\|_{\mathcal H}$ with a constant independent of $J$ and $\mathcal H$. Step 4 (the Marcinkiewicz interpolation, which uses only the norm of the Hilbert-valued input and the sublinearity of $g \mapsto \|U_Jg(\cdot)\|_{\mathcal H}$, and the Riesz--Thorin theorem for the linear operator $U_J$ between $s = 3/2$ and $s = 2$) gives \eqref{synthesis-s} for $U_J$, uniformly in $J$ and $\mathcal H$.}

Now let $2 \le q < \infty$, $1/q + 1/q' = 1$ and $J \in \NN_0$. By the duality between $L_q(\TT; \ell_2(\{0, \ldots, J\}; \mathcal H))$ and $L_{q'}(\TT; \ell_2(\{0, \ldots, J\}; \mathcal H))$, since $\psi_j$ is real and even, and by \eqref{synthesis-s} with $s = q'$,
$$
\Bigg\|\Bigg(\sum_{j=0}^J\|\psi_j * h\|_{\mathcal H}^2\Bigg)^{1/2}\Bigg\|_q
\ = \ \sup_g\Bigg|\int_\TT\Bigg\langle h, \sum_{j=0}^J\psi_j * g_j\Bigg\rangle_{\mathcal H}\Bigg|
\ \le \ \frac{C}{q' - 1}\|h\|_{L_q(\TT;\mathcal H)},
$$
where the supremum is taken over all $g = (g_j)_{j=0}^J$ with $\|(\sum_{j=0}^J\|g_j\|_{\mathcal H}^2)^{1/2}\|_{q'} \le 1$. Since $1/(q' - 1) = q - 1$, the claim follows by letting $J \to \infty$.
\hfill
\end{proof}

\begin{lemma} \label{lemma:sharp-LP}
For $2 \le q < \infty$ and $h \in L_q(\TTd)$,
$$
\Bigg\|\Bigg(\sum_{\bell \in \NN_0^{d-1}}|\Delta_\bell h|^2\Bigg)^{1/2}\Bigg\|_q \ \le \ (Cq^2)^{d-1}\|h\|_q,
$$
where $C$ depends only on $\eta_0$.
\end{lemma}

\begin{proof}
For $j = 1, \ldots, d-1$, let $F^{(j)} := (\Delta^{(1)}_{\ell_1} \cdots \Delta^{(j)}_{\ell_j}h)_{(\ell_1, \ldots, \ell_j) \in \NN_0^j}$, where $\Delta^{(i)}_{\ell_i}$ denotes the operator $\Delta_{\ell_i}$ applied in the variable $z_i$, and $F^{(0)} := h$. We show that
$$
\big\|\|F^{(j)}\|_{\ell_2(\NN_0^j)}\big\|_{L_q(\TTd)} \ \le \ Cq^2\,\big\|\|F^{(j-1)}\|_{\ell_2(\NN_0^{j-1})}\big\|_{L_q(\TTd)}, \quad j = 1, \ldots, d-1 .
$$
Fix the variables $z_i$, $i \not= j$, and consider $F^{(j-1)}$ as a function of $z_j$ with values in $\mathcal H := \ell_2(\NN_0^{j-1})$. By \eqref{psi-rho}, the components of $F^{(j)}$ are $\Delta_s\big(\psi_s *_j F^{(j-1)}_{\bell'}\big)$, $\bell' \in \NN_0^{j-1}$, $s \in \NN_0$. By the second inequality of Lemma \ref{lemma:partial-sums}, applied to the countable family $(\psi_s *_j F^{(j-1)}_{\bell'})_{(\bell', s) \in \NN_0^{j-1} \times \NN_0}$ with $s_{(\bell', s)} := s$, and by Lemma \ref{lemma:smooth-q},
$$
\int_\TT\|F^{(j)}\|_{\ell_2(\NN_0^j)}^q\,\rd z_j
\ \le \ (2q)^q\int_\TT\Bigg(\sum_{s \in \NN_0}\|\psi_s *_j F^{(j-1)}\|_{\mathcal H}^2\Bigg)^{q/2}\rd z_j
\ \le \ (2q)^q(Cq)^q\int_\TT\|F^{(j-1)}\|_{\mathcal H}^q\,\rd z_j .
$$
Integrating over the other variables (Fubini's theorem), we obtain the claim for $j$, and the lemma follows by induction, since $\|F^{(d-1)}\|_{\ell_2(\NN_0^{d-1})} = (\sum_{\bell \in \NN_0^{d-1}}|\Delta_\bell h|^2)^{1/2}$.
\hfill
\end{proof}

The constant $Cq^2$ per variable in Lemma \ref{lemma:sharp-LP} is not optimal: for $d - 1 = 1$, the best constant in the Littlewood--Paley inequality for the sharp dyadic blocks is of the order $q$ as $q \to \infty$ (Bourgain \cite{Bou1989}). An improvement of the constants in the appendix would only change the powers of $\log n$, i.e., the powers of $\log\log m$ in Corollary \ref{cor:sparse} and Theorem \ref{thm:main}.}

\section{Proof of Lemma \ref{lemma:sparse-points}}
\label{AppendixB}

The proof in \cite{CNW2016} is a modification of the method of Batson, Spielman and Srivastava \cite{BSS2012} with the barrier potentials ${\rm tr}(F(X_u - Z)^{-1}F^T)$ and ${\rm tr}(F(Z - X_l)^{-1}F^T)$, whose cost depends on $\|F\|_F^2$ instead of the dimension. Since Lemma \ref{lemma:CNW} is stated for real matrices, we use the real form of the trigonometric system. For a finite set $\Gamma \subset \ZZd$ with $\Gamma = -\Gamma$, let $\Gamma_+ \subset \Gamma \setminus \{0\}$ contain exactly one element of each pair $\{\bk, -\bk\}$, and define the unitary operator $U_\Gamma$ on $\CC^\Gamma$ by $(U_\Gamma\bc)_\bzero := c_\bzero$ (if $\bzero \in \Gamma$) and
$$
(U_\Gamma\bc)_{\bk,1} := \frac{c_\bk + c_{-\bk}}{\sqrt2},
\qquad
(U_\Gamma\bc)_{\bk,2} := \frac{c_\bk - c_{-\bk}}{i\sqrt2},
\qquad \bk \in \Gamma_+ .
$$
If $\omega_\bk = \omega_{-\bk} \in \RR$, then $U_\Gamma(\omega_\bk\overline{e_\bk(\bx)})_{\bk \in \Gamma}$ is a real vector (with the entries $\omega_\bk\sqrt2\cos(2\pi(\bk, \bx))$ and $-\omega_\bk\sqrt2\sin(2\pi(\bk, \bx))$), and $U_\Gamma HU_\Gamma^*$ is a real symmetric matrix for every matrix $H$ of the form $\sum_{i=1}^K\lambda_i\bg_i\bg_i^*$ with $K \in \NN$, $\lambda_i \in \RR$ and such vectors $\bg_i$.

\noindent
{\it Proof of Lemma \ref{lemma:sparse-points}.}

Let $U_h := U_{Q_{n'}}$ and $U_t := U_{Q_{n_1} \setminus Q_{n'}}$. Since $Q_{n'}$ and $Q_{n_1} \setminus Q_{n'}$ are symmetric and $w_\bk = w_{-\bk}$, the vectors
$$
\bg_i := U_h\be'(\bx^i) \in \RR^{N'},
\qquad
\tilde\bt_i := U_t\bt_i, \quad \bt_i := (w_\bk\overline{e_\bk(\bx^i)})_{\bk \in Q_{n_1} \setminus Q_{n'}},
$$
are real, and 
$$
\tilde H_0 := U_hH_0U_h^* = M_0^{-1}\sum_{i=1}^{M_0}\bg_i\bg_i^T
$$
 is real symmetric and positive definite. Let $\tilde H_0 = RR^T$ be its Cholesky factorization, i.e., $R$ is the (unique) lower triangular matrix with positive diagonal entries such that $\tilde H_0 = RR^T$; it exists since $\tilde H_0$ is symmetric and positive definite, and it is computed with $O(N'^3)$ field operations and $N'$ positive square roots. We use only that $R$ is invertible and $\|R\|^2 = \|RR^T\| = \|\tilde H_0\| = \|H_0\|$. Similarly, on $\mathcal E_4(\delta/4)$, the matrix 
 $$\Theta_0 := M_0^{-1}\sum_{i=1}^{M_0}\bbeta(\bx^i)\bbeta(\bx^i)^T$$ 
 is positive definite; let $\Theta_0 = R_\Theta R_\Theta^T$ be its Cholesky factorization, $\|R_\Theta\|^2 = \|\Theta_0\| \le 5/4$. For $i = 1, \ldots, M_0$, we put $\bv_i := R^{-1}\bg_i/\sqrt{M_0} \in \RR^{N'}$, 
 $\bh_i := R_\Theta^{-1}\bbeta(\bx^i)/\sqrt{M_0} \in \RR^{D_n}$ and
$$
\bz_i := \big(\bv_i, \ M_0^{-1/2}\tilde\bt_i, \ \bh_i\big) \in \RR^{N'} \oplus \RR^{Q_{n_1} \setminus Q_{n'}}\oplus \RR^{D_n},
\qquad
Z := \sum_{i=1}^{M_0}\bz_i\bz_i^T .
$$
The upper left block of 
$Z$ is $$\sum_{i=1}^{M_0}\bv_i\bv_i^T = R^{-1}\tilde H_0R^{-T} = I,$$  by $\mathcal E_3$ (applied to sequences supported in $Q_{n_1} \setminus Q_{n'}$) its middle diagonal block $U_t(M_0^{-1}\sum_{i=1}^{M_0}\bt_i\bt_i^*)U_t^*$ is at most $2I$, and its lower right block is 
$$\sum_{i=1}^{M_0}\bh_i\bh_i^T = R_\Theta^{-1}\Theta_0R_\Theta^{-T} = I.$$
 For a positive semidefinite block matrix, the quadratic form at $(\bc, \bc', \bc'')$ is at most 
 $$(\|\bc\|_2 + \sqrt2\|\bc'\|_2 + \|\bc''\|_2)^2 \le 4(\|\bc\|_2^2 + \|\bc'\|_2^2 + \|\bc''\|_2^2).$$ 
 Hence, using the bound of $W$ in the proof of Lemma \ref{lemma:events}(iii) and $D_n \le N \le N'$,
$$
\|Z\| \ \le \ 4,
\quad
{\rm tr}\,Z \ = \ N' + \sum_{\bk \in Q_{n_1} \setminus Q_{n'}}w_\bk^2  + D_n \ \le \ (C_r + 1)N' .
$$
Let $F$ be the real $M_0 \times (|Q_{n_1}| + D_n)$ matrix with the rows $\bz_i^T/2$. Then $F^TF = Z/4$, $\|F\|^2 \le 1$ and 
$$\|F\|_F^2 = {\rm tr}\,F^TF =\ {\rm tr}\,Z/4 \le (C_r + 1)N'/4 =: k_0.$$ 
By Lemma \ref{lemma:CNW} with $\eta := \delta/32$, there is a real diagonal matrix $S$ with at most $C_5k_0\eta^{-2} \le C\delta^{-2}N'$ nonzero entries such that, with $\sigma_i := S_{ii}^2 \ge 0$,
\begin{equation} \label{CNW-Z}
\Bigg\|\sum_{i=1}^{M_0}\sigma_i\bz_i\bz_i^T - Z\Bigg\| \ \le \ 4\eta \ = \ \frac\delta 8 .
\end{equation}
Let $J := \{i: \sigma_i \not= 0\}$ and $\lambda_i := \sigma_i/M_0$, $i \in J$. Then (i) holds.

(ii): The upper left block of \eqref{CNW-Z} gives 
$$\|\sum_{i \in J}\sigma_i\bv_i\bv_i^T - I\| \le \delta/8,$$
 and 
 $$U_hH'_\lambda U_h^* = \sum_{i \in J}\lambda_i\bg_i\bg_i^T = R(\sum_{i \in J}\sigma_i\bv_i\bv_i^T)R^T.$$
  Hence, $$U_h(H'_\lambda - I)U_h^* = R(\sum_{i \in J}\sigma_i\bv_i\bv_i^T - I)R^T + (\tilde H_0 - I)$$
   and $$\|H'_\lambda - I\| \le \|R\|^2\delta/8 + \|H_0 - I\| \le \frac54\cdot\frac{\delta}{8} + \frac\delta4 \le \delta.$$
    The matrix $H_\lambda$ is a principal submatrix of $H'_\lambda$. For $t = \sum_{\bk \in Q_{n'}}c_\bk e_\bk$, we have $t(\bx^i) = \be'(\bx^i)^*\bc$, and hence 
    $$\sum_{i \in J}\lambda_i|t(\bx^i)|^2 = \bc^*H'_\lambda\bc \le (1 + \delta)\|\bc\|_2^2.$$

(iii): In the same way, the lower right block of \eqref{CNW-Z} gives $\|\sum_{i \in J}\sigma_i\bh_i\bh_i^T - I\| \le \delta/8$, and for
$$
\Theta_\lambda := \sum_{i \in J}\lambda_i\bbeta(\bx^i)\bbeta(\bx^i)^T = R_\Theta\Bigg(\sum_{i \in J}\sigma_i\bh_i\bh_i^T\Bigg)R_\Theta^T
$$
we obtain
$$
\|\Theta_\lambda - I\| \ \le \ \frac54\cdot\frac\delta8 + \frac\delta4 \ \le \ \delta .
$$ Let $R \in \Dd_n$. Since $\chi_R$ belongs to the span of the orthonormal system $\Bb^{(n)}$, we have $\chi_R = \sum_{h \in \Bb^{(n)}}c_hh$ with $\|\bc\|_2^2 = \|\chi_R\|_2^2 = |R|$, and $\chi_R(\bx^i) = \bbeta(\bx^i)^T\bc$. Hence,
$$
\mu_\lambda(R) \ = \ \sum_{i \in J}\lambda_i|\chi_R(\bx^i)|^2 \ = \ \bc^T\Theta_\lambda\bc \ \le \ (1 + \delta)|R| .
$$

(iv): Let $L := d + 1$. For $t \in [-1/2, 1/2)$ and $u \in \NN_0$, let $m \in \NN_0$ be the smallest integer with $|t| \le 2^{m - u}$. If $m \ge 1$, then $|t| > 2^{m-1-u}$ and $(1 + 2^u|t|)^{-L} \le 2^{-L(m-1)}$; this holds also for $m = 0$. Hence,
$$
\prod_{j=1}^d\big(1 + 2^{u_j}|z_j - x_j|\big)^{-L} \ \le \ \sum_{\bm \in \NN_0^d}2^{-L(|\bm|_1 - d)}\chi_{B_\bm(\bz)}(\bx),
$$
where
$$
B_\bm(\bz) := \big\{\by: |y_j - z_j| \le 2^{m_j - u_j}, \ j = 1, \ldots, d\big\}.
$$
Let $a_j := \max\{u_j - m_j, 0\}$. The arc $\{y_j: |y_j - z_j| \le 2^{m_j - u_j}\}$ of $\TT$ is covered by at most three dyadic intervals $I_{a_j,l}$ (by $I_{0,0} = \TT$ if $m_j \ge u_j$). Hence, $B_\bm(\bz)$ is covered by at most $3^d$ rectangles $R \in \Dd_n$ (note that $|\ba|_1 \le |\bu|_1 \le n$) with $|R| = 2^{-|\ba|_1} \le 2^{|\bm|_1 - |\bu|_1}$, and by (iii),
$$
\mu_\lambda(B_\bm(\bz)) \ \le \ 2\cdot3^d2^{|\bm|_1 - |\bu|_1} .
$$ Therefore, the left-hand side of (iv) is at most
$$
2\cdot3^d2^{Ld}2^{-|\bu|_1}\sum_{\bm \in \NN_0^d}2^{-(L-1)|\bm|_1} \ \le \ C2^{-|\bu|_1} .
$$

(v): Let $\ba = \ba' + \ba''$, where $\ba'$ is supported in $Q_{n_1}$ and $\ba''$ outside $Q_{n_1}$. Let $\by_i := (w_\bk\overline{e_\bk(\bx^i)})_{\bk \in Q_{n_1}}$, so that 
$$\sum_{\bk \in Q_{n_1}}w_\bk a'_\bk e_\bk(\bx^i) = \by_i^*\ba'.$$ 
Let $U := U_h \oplus U_t$, $W_h := {\rm diag}(w_\bk)_{\bk \in Q_{n'}} \le I$ and $\hat W := U_hW_hU_h^*$, $\|\hat W\| \le 1$. Then
$$
U\by_i \ = \ (\hat W\bg_i, \tilde\bt_i) \ = \ \sqrt{M_0}\,G\bz'_i,
\qquad
\bz'_i := (\bv_i, M_0^{-1/2}\tilde\bt_i),
\qquad
G := {\rm diag}(\hat WR, I),
$$
and $\|G\|^2 \le \max\{\|R\|^2, 1\} \le 1 + \delta/4$. The matrix $Z' := \sum_{i=1}^{M_0}\bz'_i\bz_i'^T$ is a principal submatrix of $Z$, and as above $\|Z'\| \le 3$. Hence, by \eqref{CNW-Z},
\begin{align*}
\sum_{i \in J}\lambda_i|\by_i^*\ba'|^2
& \ = \ \sum_{i \in J}\lambda_i|(U\by_i)^*(U\ba')|^2 \ = \ (U\ba')^*G\Bigg(\sum_{i \in J}\sigma_i\bz'_i\bz_i'^T\Bigg)G^*(U\ba')
\\
& \ \le \ \tfrac54\Big(3 + \tfrac{1}{32}\Big)\|\ba'\|_2^2 \ \le \ 4\|\ba'\|_2^2 .
\end{align*}
By the Cauchy--Schwarz inequality and \eqref{R_{n_1}},
$$
\Bigg|\sum_{\bk \notin Q_{n_1}}w_\bk a''_\bk e_\bk(\bx)\Bigg|^2 \ \le \ R_{n_1}\|\ba''\|_2^2 \ \le \ \|\ba''\|_2^2,
$$
and since $\bzero \in Q_{n'}$, (ii) gives $\sum_{i \in J}\lambda_i \le 1 + \delta \le 5/4$. Therefore, the left-hand side of (v) is at most
$$
2\cdot4\|\ba'\|_2^2 + 2\cdot\frac54\|\ba''\|_2^2 \ \le \ 8\|\ba\|_2^2 .
$$

Finally, the matrix $F$ has $M_0$ rows and $|Q_{n_1}| + D_n \le C2^{n_1}n_1^{d-1}$ columns, both polynomial in $|Q_n|$ for fixed $d$, $p$, $r$, and its entries are obtained from trigonometric functions of the points, the weights $w_\bk$ (powers of the fixed number $2^{-r}$) and the values $0$, $\pm2^{(k-1)/2}$ of the Haar functions. The Cholesky factorizations, the matrix $S$ of \cite{CNW2016} and the weights are computed with a number of operations polynomial in these sizes, in a model of real arithmetic with field operations, comparisons, positive square roots and the evaluation of trigonometric functions. We do not analyze bit complexity or finite precision. The selection is deterministic conditionally on $X_0$.
\hfill
\endproof

\bibliographystyle{abbrv}

\bibliography{Improvement}

\begin{thebibliography}{10}

\bibitem{BSU2023}
F.~Bartel, M.~Sch{\"a}fer, and T.~Ullrich.
\newblock {Constructive subsampling of finite frames with applications in
  optimal function recovery}.
\newblock {\em Appl. Comput. Harmon. Anal.}, 65:209--248, 2023.

\bibitem{BSS2012}
J.~Batson, D.~A. Spielman, and N.~Srivastava.
\newblock {Twice-Ramanujan sparsifiers}.
\newblock {\em SIAM J. Comput.}, 41:1704--1721, 2012.

\bibitem{BCP1962}
A.~Benedek, A.~P. Calder{\'o}n, and R.~Panzone.
\newblock {Convolution operators on Banach space valued functions}.
\newblock {\em Proc. Nat. Acad. Sci. U.S.A.}, 48:356--365, 1962.

\bibitem{BL1976}
J.~Bergh and J.~L{\"o}fstr{\"o}m.
\newblock {\em {Interpolation Spaces. An Introduction}}.
\newblock Springer-Verlag, Berlin-New York, 1976.

\bibitem{Bou1989}
J.~Bourgain.
\newblock {On the behavior of the constant in the Littlewood--Paley
  inequality}.
\newblock In {\em Geometric Aspects of Functional Analysis (1987--88)}, volume
  1376 of {\em Lecture Notes in Math.}, pages 202--208. Springer, Berlin, 1989.

\bibitem{CDKU2026}
A.~Chkifa, M.~Dolbeault, D.~Krieg, and M.~Ullrich.
\newblock {Constructive discretization and approximation in reproducing kernel
  Hilbert spaces}, 2026.
\newblock arXiv:2602.18719.

\bibitem{CM2017}
A.~Cohen and G.~Migliorati.
\newblock {Optimal weighted least-squares methods}.
\newblock {\em SMAI J. Comput. Math.}, 3:181--203, 2017.

\bibitem{CNW2016}
M.~B. Cohen, J.~Nelson, and D.~P. Woodruff.
\newblock {Optimal approximate matrix product in terms of stable rank}.
\newblock In {\em 43rd International Colloquium on Automata, Languages, and
  Programming (ICALP 2016)}, volume~55 of {\em LIPIcs}, pages 11:1--11:14,
  2016.
\newblock doi:10.4230/LIPIcs.ICALP.2016.11. Full version: arXiv:1507.02268
  (Theorem 5 there).

\bibitem{DTU18B}
D.~{D\~ung}, V.~N. Temlyakov, and T.~Ullrich.
\newblock {\em {Hyperbolic Cross Approximation}}.
\newblock Advanced Courses in Mathematics - CRM Barcelona,
  Birkh\"auser/Springer, 2018.

\bibitem{DKT1998}
R.~A. DeVore, S.~V. Konyagin, and V.~N. Temlyakov.
\newblock {Hyperbolic wavelet approximation}.
\newblock {\em Constr. Approx.}, 14(1):1--26, 1998.

\bibitem{DKU2023}
M.~Dolbeault, D.~Krieg, and M.~Ullrich.
\newblock {A sharp upper bound for sampling numbers in $L_2$}.
\newblock {\em Appl. Comput. Harmon. Anal.}, 63:113--134, 2023.

\bibitem{Gra2008}
L.~Grafakos.
\newblock {\em {Classical Fourier Analysis}}, volume 249 of {\em Graduate Texts
  in Mathematics}.
\newblock Springer, New York, 2nd edition, 2008.

\bibitem{HV2000}
B.~Hollenbeck and I.~E. Verbitsky.
\newblock {Best constants for the Riesz projection}.
\newblock {\em J. Funct. Anal.}, 175:370--392, 2000.

\bibitem{KKLT2022}
B.~Kashin, E.~Kosov, I.~Limonova, and V.~Temlyakov.
\newblock {Sampling discretization and related problems}.
\newblock {\em J. Complexity}, 71:101653, 2022.

\bibitem{KPUU2025}
D.~Krieg, K.~Pozharska, M.~Ullrich, and T.~Ullrich.
\newblock {Sampling recovery in $L_2$ and other norms}.
\newblock {\em Math. Comp.}, 2025.
\newblock Published online October 6, 2025, https://doi.org/10.1090/mcom/4148.

\bibitem{KU2021a}
D.~Krieg and M.~Ullrich.
\newblock {Function values are enough for $L_2$-approximation}.
\newblock {\em Found. Comput. Math.}, 21(4):1141--1151, 2021.

\bibitem{KU2021b}
D.~Krieg and M.~Ullrich.
\newblock {Function values are enough for $L_2$-approximation: Part II}.
\newblock {\em J. Complexity}, 66:101569, 2021.

\bibitem{MZ1939}
J.~Marcinkiewicz and A.~Zygmund.
\newblock {Quelques in\'egalit\'es pour les op\'erations lin\'eaires}.
\newblock {\em Fund. Math.}, 32:115--121, 1939.

\bibitem{MU2021}
M.~Moeller and T.~Ullrich.
\newblock {$L_2$-norm sampling discretization and recovery of functions from
  RKHS with finite trace}.
\newblock {\em Sampl. Theory Signal Process. Data Anal.}, 19(2), 2021.

\bibitem{ST1987}
H.-J. Schmeisser and H.~Triebel.
\newblock {\em {Topics in Fourier Analysis and Function Spaces}}.
\newblock Wiley, Chichester, 1987.

\bibitem{Tem2018}
V.~Temlyakov.
\newblock {\em {Multivariate Approximation}}, volume~32 of {\em Cambridge
  Monographs on Applied and Computational Mathematics}.
\newblock Cambridge University Press, Cambridge, 2018.

\bibitem{Tem2021}
V.~Temlyakov.
\newblock {Sampling discretization of integral norms of the hyperbolic cross
  polynomials}.
\newblock {\em Proc. Steklov Inst. Math.}, 312, 2021.
\newblock arXiv:2005.05967.

\bibitem{Tem1993}
V.~N. Temlyakov.
\newblock {On approximate recovery of functions with bounded mixed derivative}.
\newblock {\em J. Complexity}, 9(1):41--59, 1993.

\bibitem{Tem2017}
V.~N. Temlyakov.
\newblock {The Marcinkiewicz-type discretization theorems for the hyperbolic
  cross polynomials}.
\newblock {\em Jaen J. Approx.}, 2017.
\newblock arXiv:1702.01617.

\bibitem{Tro2015}
J.~A. Tropp.
\newblock {An introduction to matrix concentration inequalities}.
\newblock {\em Found. Trends Mach. Learn.}, 8(1--2):1--230, 2015.

\bibitem{Vyb2006}
J.~Vyb{\'\i}ral.
\newblock {Function spaces with dominating mixed smoothness}.
\newblock {\em Dissertationes Math.}, 436:1--73, 2006.

\end{thebibliography}

\end{document}